\documentclass[10pt,letterpaper]{amsart}

\usepackage{amssymb}
\usepackage{amsthm}
\usepackage{epsfig} 
\usepackage{epic,eepic}
\usepackage{xcolor}
\usepackage{comment}
\usepackage{enumitem}
\usepackage{geometry}

\newtheorem{thm}{Theorem}[section]
\newtheorem{prop}[thm]{Proposition}
\newtheorem{lem}[thm]{Lemma}
\newtheorem{cor}[thm]{Corollary}

\theoremstyle{definition}
\newtheorem{definition}[thm]{Definition}

\theoremstyle{remark}
\newtheorem{remark}[thm]{Remark}

\usepackage{hyperref}

\usepackage{esint}

\newcommand{\D}{\mathcal{D}}

\renewcommand{\S}{\mathcal{S}}
\newcommand{\R}{\mathbb{R}}
\newcommand{\p}{\partial}

\renewcommand{\O}{\Omega}
\newcommand{\spt}{\operatorname{spt}}

\newcommand{\supp}{\operatorname{supp}}
\newcommand{\eps}{\epsilon}

\renewcommand{\div}{\text{div}}

\renewcommand{\tt}[1]{\text{#1}}

\numberwithin{equation}{section}

\begin{document}

\title[Sadovskii Vortices in a Strip]{Existence and Orbital Stability of Sadovskii Vortices in a Strip}


\author{Zelin Dong}
\address{Department of Mathematics, The Chinese University of Hong Kong, Shatin, NT, Hong Kong SAR}
\email{1155173731@link.cuhk.edu.hk}

\flushbottom

\begin{abstract}

In this paper, we establish the existence and orbital stability of Sadovskii vortices in a two-dimensional strip, extending to the strip both the penalized energy framework of Abe and Choi \cite{abe2022stability} for Lamb dipoles and the Sadovskii-vortex theory of Abe, Choi, Jeong, Sim and Woo \cite{abe2025existence}. The recent work by Abe, Choi and Jeong \cite{Abe2025StabilityOL} (which removes $L^1$ constraint) left open the challenge of an $\|\cdot\|_{L^p}+\|x_2\cdot\|_{L^1}$-norm stability theory on $2D$ infinite strips $\S$. On $\S$, we prove that the penalized energy functional on a proper admissible space admits a minimizer for all $p>1$. Every minimizer is compactly supported, travels at a positive speed, and has contact support near $x_2=0$. Its odd-in-$x_2$ extension is therefore a strip version of a Sadovskii vortex in the sense of \cite[Definition 1.1]{abe2025existence}. Moreover, every such minimizer satisfies an Euler--Lagrange equation $\omega^{p-1} = \lambda\|\omega\|_{L^p}^{p-\kappa}(\psi - W x_2)_+$.  Based on the existence, we demonstrate that the set of minimizers is orbitally stable under the Eulerian dynamics. 
The absence of spatial scaling and homogeneity  necessitates a reconstruction of the entire proof: first prove the existence of minimizers, then, on the basis of this existence, establish further properties of the minimization problem, and hence refine the concentration compactness argument to establish the general convergence theorem and stability.

\end{abstract}

\maketitle

\tableofcontents

\thispagestyle{empty}

\section{Introduction}

\subsection{Background and Motivation}\label{sec:background and motivation}

The two-dimensional Euler equations for the motion of an inviscid, incompressible fluid on a fixed domain $\S\subseteq \R^2_+$ are given in vorticity form by
\begin{align}
    \p_t \omega +u\cdot\nabla \omega&= 0, ~ \quad \omega(x,0)=\omega_0(x) \quad \tt{ in } \S.  \label{eqn:vorticity equation}
\end{align}
Here, $\omega$ is the vorticity of the flow, and the fluid velocity $u$ satisfies the slip boundary condition: 
\begin{align*}
    u\cdot \mathcal{N}=0,
\end{align*}
where \(\mathcal{N}\) is the unit outward normal. When the Biot-Savart law is applicable on $\S$, the velocity $u$ is recovered from $\omega$ in the sense that 
\begin{align}
    u(x,t)=-\nabla^\perp \int_{\S} G(x,y)\omega(y,t)dy, \label{def:recover velocity vector field}
\end{align}
where $\nabla^\perp=(-\p_2,\p_1)$ and $G$ is the Green's function for the Dirichlet problem in $\S$. It will be convenient for us to define the stream function associated with $\omega$:
\begin{align}
    \psi(x,t)=\int_{\S} G(x,y) \omega(y,t)dy, \label{def:stream function}
\end{align}
so that $-u(x,t)=\nabla^\perp \psi$. In addition, in this paper, when conducting a discussion at a fixed time, the time variable $t$ will be omitted, i.e., $\omega (\cdot, t) = \omega (\cdot), \psi (\cdot, t) = \psi (\cdot) $ and $u(\cdot, t) = u(\cdot) $.

A natural question is whether solutions remain stable for long times. In general, the answer is negative. For 2D Euler equations in a disk, Kiselev and Šverák \cite{kiselev2014small} constructed solutions whose vorticity gradient grows double‑exponentially. Similar mechanisms were exploited on the torus $\mathbb{T}^2$ by Zlato{\v{s}} \cite{zlatovs2015exponential}, applied to smooth domains with an axis of symmetry by Xu \cite{xu2016fast}, and also for free-boundary problems by Hu, Luo, and Yao \cite{hu2024small}, demonstrating that instability can occur generically.

Nevertheless, stability can be established for certain domains with suitable classes of initial data. Cao and Wang \cite{cao2021nonlinear} proved nonlinear stability of highly concentrated vortex patches near non‑degenerate minima of the Robin function; Cao, Wan, and Wang \cite{cao2019nonlinear} showed orbital stability for kinetic energy maximizing patches; Choi, Jeong, and Lim \cite{choi2022stability} studied the stability of monotone, nonnegative, and compactly supported vorticities in a half cylinder. Earlier work by Burton \cite{burton2005global} and Turkington \cite{turkington1987evolution} established foundational stability results for vortex patches using rearrangement techniques.

These results have a common shape. A family of steady states is fixed in advance, and one asks whether the flow stays close to it in a norm adapted to the conserved quantities. Two questions are left open. The first concerns the domain: on a general domain that is neither flat nor symmetric, neither the impulse nor spatial scaling survives, and one asks which steady states are then available.

The second concerns the family itself, which is usually produced by a variational problem with an explicit solution depending on a parameter, for example, Lamb dipoles and their rescalings, or characteristic functions; see 
\cite{abe2022stability}, \cite{abe2025existence}, \cite{abe2025stability}, \cite{Abe2025StabilityOL}, \cite{abe2026lamb}, \cite{abe2026variational}, \cite{cao2019nonlinear}, \cite{cao2021nonlinear}, \cite{choi2024stability}, and \cite{choi2022stability}. In the strip this second question has a qualitative answer: the minimizers are not explicit, but every one of them is a Sadovskii vortex, so the reference family has a definite structure after all (Theorem \ref{thm:stable wrt minimizer}(i)).


\subsection{The penalized-energy approach} \label{sec:penalized energy}
A variational approach based on minimizing a penalized energy has been successfully applied to prove the orbital stability of vortex patches. Abe and Choi \cite{abe2022stability} established the stability of Lamb dipoles in the half-plane $\R_+^2$ by considering the minimization problem
\begin{align*}
    \widetilde{I}_{\mu,\nu,\lambda}(2)=\inf_{\omega \in \widetilde{K}_{\mu,\nu}}\{-E_{2,\lambda}[\omega]\}, 
\end{align*}
where $\widetilde{K}_{\mu,\nu}$ is a class of admissible vorticities with fixed first moment and bounded $L^1$-norm, and $E_{2,\lambda}$ is the penalized energy. In their setting, $\mu$ is the impulse, $\nu$ the mass bound, $\lambda$ the penalty coefficient, and the argument $2$ is the exponent $p$ of the minimization problem studied there.

In recent years, their variational approach has been extended to many further problems. Choi, Jeong, and Yao \cite{choi2024stability} used the monotonicity of the first moment and pointwise kernel estimates to study the orbital stability of a pair of opposite-signed Lamb dipoles under odd-odd symmetry, as well as concentrated vortices in a quadrant. Abe, Choi, and Jeong \cite{Abe2025StabilityOL} overcame the $L^1$-norm restriction required for stability in Abe and Choi \cite{abe2022stability}. Abe, Choi, Jeong, Sim, and Woo \cite{abe2025existence} focused on problems with $L^p$-norm structure and proved the existence and stability of Sadovskii vortices. 
In addition, the results of Abe, Jeong, and Yao \cite{abe2025stability} focus on the stability of linear superpositions of $N$ Lamb dipoles, as well as on the stability obtained by separating out a Lamb dipole from the slower part. Jeong, Qin, and Woo \cite{jeong2026karman} derive a variational theory for von Kármán vortex streets. In contrast, Abe, Choi, Jeong, and Qin \cite{abe2026lamb} established dipole stability in a certain subdomain without assuming nonnegativity, which constitutes a significant breakthrough. In a joint work with Luo \cite{dong2026massconstrainedsteadyvortices2d}, we prove $L^p$ stability for every $p>1$ on domains with non-flat boundaries without a sign condition, and describe how the structure of the stability reference set varies with $p$ there.

\begin{table}[htbp]
    \centering
    \begin{tabular}[htbp]{|c|c|c|c|c|}\hline
    Paper & Domain & $p$ & A priori bound & Result \\\hline 
    Abe–Choi \cite{abe2022stability} & $\R^2_+$ & $p=2$ & $L^1$ & Lamb Dipole Stability \\ \hline
    Abe–Choi–Jeong \cite{Abe2025StabilityOL} & $\R^2_+$ & $p=2$ & -- & Lamb Dipole Stability \\ \hline
    Abe–Choi–Jeong–Sim–Woo \cite{abe2025existence} & $\R^2_+$ & $p>1$ & -- & Sadovskii Vortex \\ \hline
    Jeong-Qin-Woo \cite{jeong2026karman} & $\mathbb{T} \times\R $ & $p=1$ & -- & von Kármán vortex streets \\ \hline
    Dong-Luo \cite{dong2026massconstrainedsteadyvortices2d} & $\D$ & $p>1$ & $L^1$ & $L^p$-norm stability \\ \hline
    This work & $\S$ & $p>1$ & -- & Sadovskii vortex in a strip \\ \hline
    \end{tabular}
    \caption{Summary of orbital stability of single vortex configurations in the penalized-energy framework.}
    \vspace{-0.5 cm}
\end{table}

What remains open in this line of work is to establish, on domains beyond the half-plane, the stability with respect to the norm $\|\cdot\|_{L^p}+\|x_2\cdot\|_{L^1}$ for $p>1$. The corresponding statement on $\R_+^2$ is known: in \cite{abe2025existence}, the authors studying optimizers of the kinetic energy, from which the stability with respect to this norm follows. As for the domain studied in \cite{dong2026massconstrainedsteadyvortices2d}, the non-flat boundary implies that the impulse is no longer conserved, so that only stability with respect to $\|\cdot\|_{L^p}$ can be established. It is worth noting that for domains other than $\R_+^2$ on which the impulse is conserved, such as the strip $\S$ discussed in this paper, their method breaks down precisely because of the scaling-variant nature of the setting. Consequently the original proof strategy fails in $\S$, and the present paper has to reconstruct the entire argument.

At the same time, as remarked in \cite{abe2025existence}, $p=4/3$ is a critical point for the penalized method. Unlike the explanation given there, where the failure of $I_{\mu,\lambda}<0$ for all $\mu, \lambda$ is put forward as the cause, the critical point in this paper arises from the critical exponent of the $L^p$-norm in the kinetic energy estimate (Proposition \ref{prop:estimate for kinetic energy} and Remark \ref{remark:optimal choice of beta} below) together with Young's inequality. To overcome this critical-point obstruction, we add a new parameter $\kappa$ to the penalized energy and study monotonicity and continuity without assuming the sign of $I_{\mu,\lambda}$, together with strict subadditivity in the regime $I_{\mu,\lambda}<0$..

\subsection{Notations and Main results} \label{sec:main results}

The main goal of this paper is to establish $\|\cdot\|_{L^p}+\|x_2\cdot\|_{L^1}$ stability for every $p>1$. There are two main theorems: Theorem \ref{thm:general convergence theorem} is a general convergence theorem for minimizing sequences, and Theorem \ref{thm:stable wrt minimizer} identifies every minimizer as a Sadovskii vortex and establishes the Lyapunov stability of the set of minimizers. We begin by presenting the definitions and notations {that} will be used in this paper.
\begin{definition} \label{def:strip_assumption}
    The strip is defined by $\S=\R \times (0,H_0)$, $H_0>0$, and its Green’s function is
    \begin{align}
        G(x,y)=&\frac{1}{4\pi}\ln\Big(1+\frac{\sin(\frac{\pi}{H_0}x_2)\sin(\frac{\pi}{H_0}y_2)}{\sinh(\frac{\pi}{2H_0}(x_1-y_1))^2+\sin(\frac{\pi}{2H_0}(x_2-y_2))^2}\Big). \label{def:green's function for strip}
    \end{align}
\end{definition}

\begin{remark}
    The strip is the natural domain on which to test how much of the half-plane argument survives. The impulse $\int_\S x_2\omega\,dx$ is still conserved and the horizontal translation still acts, so that the symmetrization behind \cite{abe2022stability} remains available; on the other hand, the strip is not invariant under scaling, so that the reduction of $(\mu,\lambda)$ to $(1,1)$ used in \cite{Abe2025StabilityOL} and \cite{abe2025existence} has no analogue.
\end{remark}

In this paper we establish the existence and stability of \textit{Sadovskii vortices in a strip}: these are traveling-wave profiles of the form of an odd-symmetric dipole. The definition below is \textit{Sadovskii vortices in $\R^2$} \cite[Definition 1.1]{abe2025existence} adapted to the strip:
\begin{definition}\label{def:Sadovskii vortex}
    A function $\overline\omega\in L^\infty(\R\times(-H_0,H_0))$ is called a Sadovskii vortex in strip if it satisfies the following properties
    \begin{itemize}
        \item \textbf{Compactly supported.} $\overline\omega$ is compactly supported.
        \item \textbf{Traveling wave.} There exists a constant $W>0$ such that
        \begin{align*}
            \omega(t,x):=\overline\omega(x-We_1t)
        \end{align*}
        solves the Euler equations \eqref{eqn:vorticity equation} in the weak sense on the doubled strip $\R\times(-H_0,H_0)$, with the velocity field induced by $\overline\omega$ on the doubled strip through the Biot--Savart law.
        We refer to $W$ as the traveling speed of $\overline\omega$.
        \item \textbf{Odd symmetric dipole.} The vorticity $\overline\omega$ is odd in the $x_2$-variable:
        \begin{align*}
            \overline\omega(x_1,x_2)=-\overline\omega(x_1,-x_2)\geq 0 \tt{ for any } x_1\in \R, 0<x_2<H_0.      
        \end{align*}
        \item \textbf{Touching.} The dipole exhibits full contact; there exist $r>0$ and $c\in \R$ such that
        \begin{align}
            \{x\in \R\times(-H_0,H_0) \mid |x-(c,0)|<r  \}\subseteq \supp \overline\omega. \label{def:touching scale}
        \end{align}
    \end{itemize}
\end{definition}
\begin{remark}\label{remark:odd extension}
    On the doubled strip $\R\times(-H_0,H_0)$ the stream function and the velocity are
    \begin{align*}
        \tilde\psi(x)=\int_{\R\times(-H_0,H_0)}\tilde G(x,y)\,\overline\omega(y)\,dy,
        \qquad \tilde u=-\nabla^\perp\tilde\psi,
    \end{align*}
    where $\tilde G$ is the Dirichlet Green function of the doubled strip. For an odd in $x_2$ function $\overline\omega$, its stream function $\tilde\psi$ also odd in $x_2$. Hence $\tilde\psi(x_1,0)=0$ and
    \begin{align*}
        \tilde u_2(x_1,0)=-\p_1\tilde\psi(x_1,0)=0.
    \end{align*}
    Thus the line $\{x_2=0\}$ carries no flux. For the odd extension $\overline\omega$ of $\omega$, the weak formulation on the doubled strip is equivalent to the weak formulation on $\S$ with $u$ and $\psi$ given by \eqref{def:recover velocity vector field} and \eqref{def:stream function}, so that $\overline\omega$ and $\omega$ have the same traveling speed. In particular, $\overline\omega$ solves \eqref{eqn:vorticity equation} on $\R\times(-H_0,H_0)$ if and only if $\omega$ does on $\S$.
\end{remark}


For convenience, we shall occasionally use the term \textit{Sadovskii vortex} also for its restriction to the upper half-strip $\S$, i.e. $\omega:=\overline\omega|_{\S}$, whenever no confusion arises. We prove the existence and orbital stability of \textit{Sadovskii {vortices}} through the following variational problem.
\vspace{1 cm}
\begin{definition}\label{def:penalized functional}
    Let $p>1$, $\kappa>0$, $0 \leq \mu < \infty$ and $\lambda>0$. Set
    \begin{itemize}
        \item[*] Functionals: The penalized energy $E_{p,\lambda}^{(\kappa)}$ is the difference between the kinetic energy $E$ and the $L^p$-norm in the sense that, 
        \begin{align}
            E_{p,\lambda}^{(\kappa)}[\omega]=E[\omega]-\frac{1}{\kappa\lambda}\|\omega\|_{L^p}^{\kappa}, \tt{ where } E[\omega]=\frac{1}{2}\int_{\S}\int_{\S}G(x,y)\omega(x)\omega(y)dxdy. \label{def:definition of kinetic energy and penalized functional}
        \end{align}
        \item[*] The admissible space:
        \begin{align*}
            K_{\mu}(p)=\left\{\omega\in L^p(\S) \mid \omega \geq 0, \|x_2\omega\|_{L^1(\S)}=\mu \right\}.
        \end{align*}
        \item[*] The minimization problem:
            \begin{align}
                I_{\mu,\lambda}(p,\kappa)=\inf_{\omega \in K_{\mu}(p)}\{-E_{p,\lambda}^{(\kappa)}[\omega]\}. \label{def:minimizing problem}
            \end{align}
        \item[*] The reference family: The set of all minimizers of the problem \eqref{def:minimizing problem} in the admissible space.
        \begin{align*}
            S_{\mu,\lambda}(p,\kappa)=\left\{\omega\in K_{\mu}(p) \left| -E_{p,\lambda}^{(\kappa)}[\omega]=I_{\mu,\lambda}(p,\kappa) \right. \right\}.
        \end{align*}
    \end{itemize}
\end{definition}

\begin{figure}[htbp]
    \centering
    \includegraphics[width=1\linewidth]{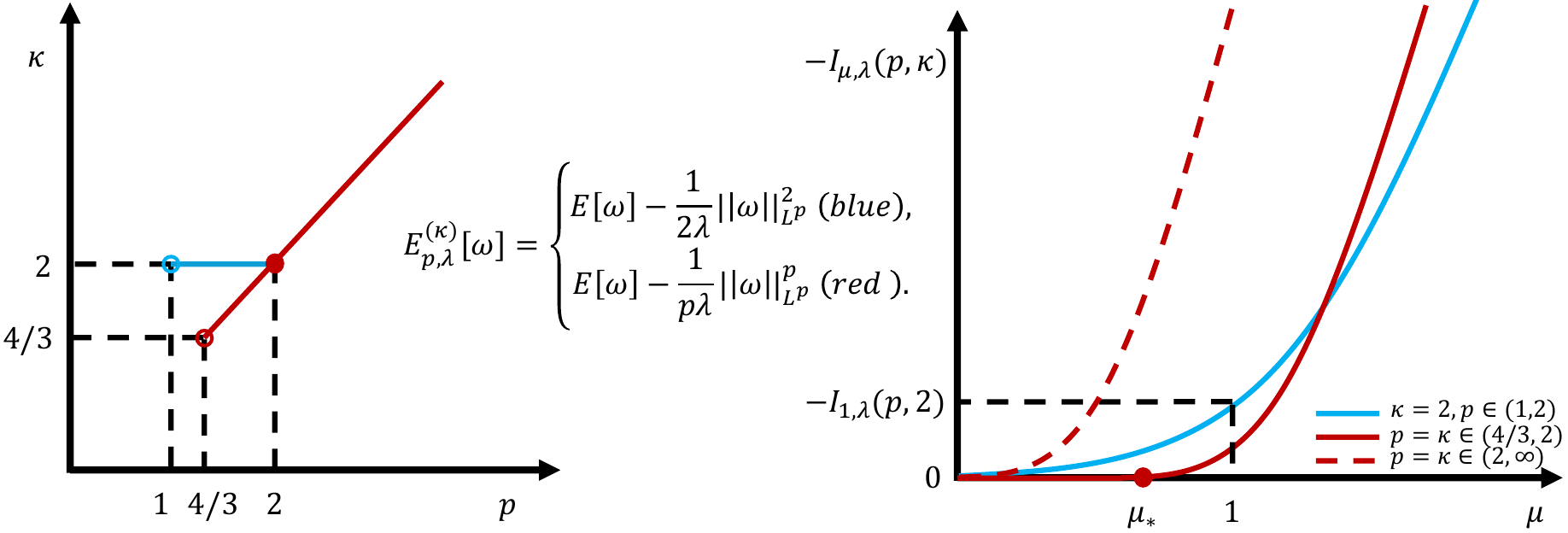}
    \caption{Choice of $(p,\kappa)$ (LHS) and behaviour of $I_{(\cdot),\lambda}(p,\kappa)$ (RHS). Here $\lambda$ is fixed, the curves are drawn in the regime $I_{\mu,\lambda}<0$, and $\mu_*:=\inf\{\mu>0:I_{\mu,\lambda}<0\}$.}
    \label{fig:choice_and_minimal_value}
\end{figure}

Throughout the paper, we assume 
\begin{align}
    (p,\kappa)\in \left( (1,2)\times\{2\} \right) \cup \{(p,p):p>4/3\} \label{def:choice of p,kappa}
\end{align}
as shown in the LHS of Figure \ref{fig:choice_and_minimal_value}. 
The RHS of Figure \ref{fig:choice_and_minimal_value} is a sketch of $I_{\mu,\lambda}(p,\kappa)$ on each branch of $(p,\kappa)$. 
Before stating the results precisely, let us describe them in words. Theorem \ref{thm:general convergence theorem} is a compactness statement for the variational problem: every minimizing sequence for $I_{\mu,\lambda}$, after a suitable horizontal translation, converges strongly to an actual minimizer in $\|\cdot\|_{L^p}+\|x_2 \cdot \|_{L^1}$. Theorem \ref{thm:stable wrt minimizer} has two parts. The first identifies the minimizers: every element of $S_{\mu,\lambda}(p,\kappa)$ is compactly supported, travels at a positive speed, and has contact support near $x_2=0$, so its odd extension is a Sadovskii vortex. The second upgrades the compactness to orbital stability: initial vorticities that are close to the set $S_{\mu,\lambda}$ of minimizers in the norm $\|\cdot\|_{L^p}+\|x_2\cdot\|_{L^1}$ remain close to that set for as long as the solution exists. The proof of Theorem \ref{thm:general convergence theorem} is the technical core of the paper; Theorem \ref{thm:stable wrt minimizer} then follows from it by a contradiction argument based on the conservation laws.

Both main theorems assume \(I_{\mu,\lambda}<0\), which by
Proposition \ref{prop:propoties of I_mu} is equivalent to
\eqref{ineq:negativity of I_mu}. The same condition guarantees that $S_{\mu,\lambda}(p,\kappa)\neq\emptyset$ (Corollary \ref{cor:existence of minimizer}), so that both statements concern a nonempty set. As a remark, since the arguments below use only \(I_{\mu,\lambda}<0\), any assumption that ensures \(I_{\mu,\lambda}<0\) may be used in place of \eqref{ineq:negativity of I_mu}.


\begin{thm}\label{thm:general convergence theorem}
    Let $p,\kappa $ satisfy \eqref{def:choice of p,kappa}, $\mu>0$ and  \(\lambda>0\) and assume \(I_{\mu,\lambda}<0\). For any minimizing sequence $\{\omega_n\}$ satisfying $\omega_n\in K_{\mu_n}(p)$, $\mu_n \rightarrow \mu $ and $-E_{p,\lambda}^{(\kappa)}[\omega_n] \rightarrow I_{\mu,\lambda}(p,\kappa)$, there exists a subsequence, still denoted by $\{\omega_n\}$, a sequence $\{y_n\}\subseteq\p\R^2_+$ and $\omega\in S_{\mu,\lambda}(p,\kappa)$ such that, $\omega_n(\cdot+y_n)\rightarrow\omega$ and $x_2\omega_n(\cdot+y_n)\rightarrow x_2\omega$ strongly in $L^p(\S)$ and $L^1(\S)$ respectively.
\end{thm}

\begin{thm}[The Sadovskii vortex family and its stability]\label{thm:stable wrt minimizer}
    Let $p,\kappa$ satisfy \eqref{def:choice of p,kappa}, \(\mu>0\), \(\lambda>0\), and assume \(I_{\mu,\lambda}<0\). The nonempty set $S_{\mu,\lambda}(p,\kappa)$ defined on $\S$ {satisfies} the following:
    \begin{enumerate}[label=\ref{thm:stable wrt minimizer}.(\roman*)]
        \item\label{thm:stable wrt minimizer-Sadovskii vortex} \textbf{Sadovskii vortex.} The odd extension of every element in $S_{\mu,\lambda}(p,\kappa)$ is a Sadovskii vortex with traveling speed $W\geq W_0$ for some $W_0=W_0(p,\kappa,\mu,\lambda,H_0)>0$, and touching scale $r=r(p,\kappa,\mu,\lambda,H_0)$ satisfying \eqref{def:touching scale} in Definition \ref{def:Sadovskii vortex}.
        \item\label{thm:stable wrt minimizer-stability} \textbf{Lyapunov stability.} The nonempty set $S_{\mu,\lambda}(p,\kappa)$ is Lyapunov stable with respect to the norm $\|\cdot\|_{L^p}+\|x_2 \cdot\|_{L^1}$ in the sense that:
        For any $\epsilon>0$, there exists $\delta>0$ such that {for every} $\xi_0\in C_c^{\infty}(\S)$ {with} $\xi_0\geq 0$, {if}
        \begin{align*}
            \inf_{\omega\in S_{\mu,\lambda}(p,\kappa)}\Big\{ \|\xi_0-\omega\|_{L^p} + \|x_2(\xi_0-\omega)\|_{L^1} \Big\}\leq \delta,
        \end{align*}
        {then} the solution $\xi(t)$ satisfies: $\forall ~ t \in [0,T_{\text{lifespan}})$,
        \begin{align}
            \inf_{\omega\in S_{\mu,\lambda}(p,\kappa)}\Big\{ \|\xi(t)-\omega\|_{L^p} + \|x_2(\xi(t)-\omega)\|_{L^1} \Big\}\leq \epsilon, \label{eqn:stable result}
        \end{align}
        where $T_{\text{lifespan}}$ denotes the lifespan of the solution to \eqref{eqn:vorticity equation} in \(\S\) with initial data \(\xi_0\).
    \end{enumerate}
\end{thm}

\begin{remark}\label{remark:half-plane comparison}
    Theorem \ref{thm:stable wrt minimizer}(i) can be regarded as the strip counterpart of \cite[Theorem 1.2]{abe2025existence}. There the scaling normalization reduces the family to a single-parameter version, so that both the speed $W$ and the touching scale $r$ are in terms of $p$ alone. Here no such normalization is available: the proof gives a uniform lower bound for the speed, not a exact value, and the touching scale is uniform on $S_{\mu,\lambda}(p,\kappa)$ for fixed parameters.
\end{remark}

In the sequel, we suppress $p,\kappa$ and write $E_{\lambda}=E_{p,\lambda}^{(\kappa)}, \ K_{\mu}=K_{\mu}(p), \ I_{\mu,\lambda} = I_{\mu,\lambda}(p,\kappa)$ and $S_{\mu,\lambda} = S_{\mu,\lambda}(p,\kappa)$ when $(p,\kappa)$ is fixed. 
Meanwhile, the geometry of $\S$ naturally induces the following weighted $L^1$ norm:
\begin{definition}\label{def:pseudo impulse}
    We set
    \begin{align*}
        L_*^1(\S)=\left\{ \omega \left|  \int_{\S} \sin(\frac{\pi}{H_0}x_2) |\omega(x)| \ dx<\infty \right. \right\}, && \|\omega\|_{L_*^1(\S)}=\int_{\S} \sin(\frac{\pi}{H_0}x_2) |\omega(x)| \ dx.
    \end{align*}
\end{definition}
\begin{remark}
    This natural quantity is useful in estimating quantities defined on $\S$. In addition, since $\sin(\frac{\pi}{H_0}x_2)\leq \frac{\pi}{H_0}x_2$, throughout the paper, we shall estimate the stream function and the kinetic energy by $L^p$ and $L_*^1$-norm, and rewrite those estimates by $\|\omega\|_{L_*^1}\lesssim_{H_0}\mu$ if necessary.
\end{remark}

The weight $\sin(\frac{\pi}{H_0} x_2)$ vanishes at both boundaries and is the natural weight for the Green's function estimates below. $L_*^1(\S)$ is used only as an auxiliary space in this paper, and we refer to $\|\cdot\|_{L_*^1}$ as the pseudo-impulse. The stability norm in Theorem \ref{thm:stable wrt minimizer} is the $x_2$-weighted $L^1$ norm, whether stability holds in the stronger $\sin(\frac{\pi}{H_0} x_2)$-weighted norm is left open.

\subsection{Difficulties and Strategies}

Three steps of the half-plane argument have no direct analogue here: the scaling normalization that reduces $\mu$ and $\lambda$ to $1$, the simultaneous proof of non-emptiness and of the general convergence theorem, and an automatic $L^p$ bound, which the penalized structure provides only for suitable $(p,\kappa)$.

\subsubsection{Loss of spatial scaling}  \label{sec:difficulty_loss_scaling}
The first and greatest difficulty is the loss of the spatial scaling invariance. As shown in Section 1.4.2 of our earlier work \cite{dong2026massconstrainedsteadyvortices2d}, spatial scaling no longer applies, and measure scaling survives only on the branch $\kappa=2$. Consequently, neither the unified scaling-invariant variational principle established in \cite{abe2025existence} nor the method in \cite{Abe2025StabilityOL} that reduces both $\mu$ and $\lambda$ to $1$ is applicable any longer. We therefore develop a general method by which the stability analysis can be carried out. The methodology introduced in this paper is expected to extend to $\R_+^2$, finite strips, and to other domains on which the impulse is conserved.

Concretely, once the scaling-invariance property fails, new methods are needed to recover the properties of $I_{(\cdot),\lambda}$ established in \cite{abe2022stability}, \cite{abe2025existence} and \cite{Abe2025StabilityOL}, such as continuity and strict subadditivity. To resolve this, we restructure the proof strategy substantially and establish these two properties for suitable $\mu,\lambda$: we first establish the non-positivity of $I_{(\cdot),\lambda}$ (Remark \ref{remark:non positivity of I}) and $S_{\mu,\lambda}\neq\emptyset$ (Corollary \ref{cor:existence of minimizer}), then using the $L^p$-boundedness of minimizing sequences (Remark \ref{remark:uniformly bounded}), we recover the continuity and strict subadditivity of $I_{(\cdot),\lambda}$; and finally, with the aid of the fact that every element of $S_{\mu,\lambda}$ has compact support (Proposition \ref{prop:compactly support of minimizer}), we complete the discussion.



\subsubsection{The escape of energy at infinity}\label{sec:difficulty of energy escape}

The second difficulty arises in the proof of $S_{\mu,\lambda}\neq\emptyset$. In the earlier results \cite{Abe2025StabilityOL}, \cite{abe2025existence} and \cite{abe2026lamb}, the authors use the scaling invariance in the half-plane mentioned above to establish $S_{\mu,\lambda}\neq\emptyset$ and their general convergence theorem at the same time. Since $\S$ lacks the scaling invariance that they used, this line of argument cannot be carried over to $\S$. In \cite{abe2022stability}, by contrast, the discussion of non-emptiness is separated from the general convergence theorem. Abe and Choi show that, for a special class of functions, the kinetic energy $E$ does not escape to infinity under weak convergence, and then prove $S_{\mu,\lambda}\neq\emptyset$ on this basis. Their approach, however, relies heavily on the boundedness of the $L^1$-norm, which is exactly what is missing here.

To overcome this, we follow mainly the line of thought in \cite{abe2022stability}. Fortunately, since the strip still possesses the $x_1$-translation invariance, its Green's function \eqref{def:green's function for strip} retains the property that, for each $x_2,y_2$, $G(x,y)$ is monotonically decreasing in $|x_1-y_1|$. Consequently the Steiner symmetrization and the rearrangement inequality remain available (Proposition \ref{prop:steiner symmetrization}). It therefore suffices to find a far-field estimate that does not depend on an upper bound for the $L^1$-norm (Proposition \ref{prop:concentration of kinetic energy}). This estimate is obtained by discarding the interpolations in the estimate and instead studying the integral of $G$ over each $y_1$-slice (Proposition \ref{prop:slip integral of Green's function}).

\subsubsection{Homogeneity and threshold $p=2$, $p=4/3$.} 
The third issue stems from the (in)homogeneity between the kinetic energy and the $L^p$-norm in the penalized energy $E_{\lambda}$. The first aspect is the breakdown of $I_{\mu,\lambda}<0$, a property that is fundamental to the whole study in this paper. In the case $I_{\mu,\lambda}=0$, the typical sequence $\{\omega_n\}$ constructed in Remark \ref{remark:non positivity of I} is a minimizing sequence whose weak limit is $0$, so that any discussion along these lines is meaningless. Moreover, even if $I_{\mu,\lambda}<0$ is achieved by introducing a lower bound on $\lambda$, the coupling between the exponent of the $L^p$-norm in the kinetic energy estimate and $\kappa$ does not always guarantee that the minimization problem $I_{\mu,\lambda}$ automatically comes with an $L^p$-norm upper bound.

To address this issue, we first discuss the optimality of the parameters in Proposition \ref{prop:estimate for kinetic energy} (Remark \ref{remark:optimal choice of beta}). On this basis, we find that the automatic \(L^p\)-norm upper bound always fails on the branch \(\kappa=p\) with \(p\leq 4/3\). To resolve this problem, we introduce the branch \(\kappa=2\), reducing the inhomogeneous problem for \(1<p<2\) to the homogeneous problem. However, this homogenization method cannot be extended to the case \(p>2\), since the superadditivity of \(\|\cdot\|_{L^p}^{\kappa}\) fails for $p>2$. This is also the source of the choice \eqref{def:choice of p,kappa} of $(p,\kappa)$ and of the two critical points \(p=4/3\) and \(p=2\).

\subsection{Related works}

\subsubsection{Remarks for vortex stability in the (half) plane}

Stability of planar vortices is classically deduced from Arnold's energy-Casimir criterion. A steady vorticity that is a strict extremum of the kinetic energy on its rearrangement class is nonlinearly stable \cite{arnold1966}. The results built on it carry a sign condition on the perturbation. For circular vortex patches stability is known only for nonnegative vorticity, and it is measured in $L^1$ \cite{sideris2009}. For radially symmetric monotone vorticities the perturbations are again assumed nonnegative \cite{choi2022radial}.

In the half-plane the reference family consists of the dipoles. Experiments and numerical simulations show vortex dipoles forming and persisting, which suggests a strong form of stability for them \cite{vanheijst1989,nielsen1997}. Their existence has been obtained by variational and desingularization methods \cite{norbury1975,smets2010}. Burton, Nussenzveig Lopes and Lopes Filho proved nonlinear stability for steady vortex pairs with prescribed impulse \cite{burton2013nonlinear}. The penalized-energy formulation and its extensions are surveyed in Subsection \ref{sec:penalized energy}, and all of them are set on a domain with a flat boundary. Quantitatively, Li, Song and Zhou bound the modulated error by $O(\delta)$ when its initial size is $\delta$ \cite{li2026}. More recently, Huang and Tong \cite{Huang2026ANV} gave a new variational approach to the Sadovskii Vortices. In the half-plane the contact with the axis is deduced in \cite{abe2025existence} from the positivity of the mirror potential; the strip's Green function has the same direct-plus-image form \eqref{def:another version of green's function}, but the image part is not sign-definite, so the half-plane argument does not carry over, and the contact is proved by a different argument in Section \ref{sec:stability}.

Dynamically, for a nonnegative vorticity in the half-plane the center of vorticity moves to the right with speed bounded away from zero, while the support stays within $O((t\log t)^{1/3})$ of the boundary \cite{iftimie2003,iftimie2007}. 

\subsubsection{Remarks for vortex stability in strips}
Most of the stability results in strips concern shear-type equilibria. In an unbounded strip, Caprino and Marchioro \cite{caprino1986} proved Lyapunov stability of nonsmooth, monotone stationary vorticities under additional restrictions on the associated velocity. In the half-cylinder $\mathbb{R}_{>0}\times\mathbb{T}$, Choi, Jeong, and Lim \cite{choi2022stability} showed that a nonnegative, compactly supported profile $\zeta=\zeta(x_1)$ that is nonincreasing in $x_1$ is nonlinearly stable against nonnegative, compactly supported perturbations in the weighted $L^1$ norm $\int_{\mathbb{R}_{>0}\times\mathbb{T}}(1+x_1)|\cdot|\,dx$ associated with the horizontal impulse. In the full strip $\mathbb{R}\times\mathbb{T}$, Beichman and Denisov \cite{beichman2017} proved the stability of the rectangular patches $\mathbf 1_{\{|x_1|<L\}}$ for $L$ sufficiently large. In the periodic cylinder $\mathbb{T}\times\mathbb{R}$, Bedrossian and Masmoudi \cite{bedrossian2015} established the asymptotic stability and inviscid damping of shear flows close to Couette. Beyond these shear-type results, two-dimensional equilibria in periodic domains have also been shown to be variationally stable. In the same cylinder
\(\mathbb{T}\times\mathbb{R}\), Jeong, Qin, and Woo \cite{jeong2026karman} obtained von K\'arm\'an streets as global maximizers of the kinetic energy without symmetry or nonnegativity assumptions. Their stability is about $L^1$-norm + \textit{impulse difference}, didn't achieve the $\|\cdot\|_{L^p}+\|x_2 \cdot\|_{L^1}$ stability as in this paper.

It is worth noting that \cite{choi2022stability} has one longitudinal boundary and one periodic direction, while \cite{jeong2026karman} has no longitudinal boundary but is periodic. In contrast, $\S$ has neither a longitudinal boundary nor periodicity, so mass may escape along \(x_1\), which is also the issue discussed in Section \ref{sec:difficulty of energy escape}. The half-plane argument controls this possibility by the scaling normalization of $(\mu,\lambda)$ or by introducing an a priori \(L^1\) bound, which is unavailable here.


\subsubsection{Remarks for vortex stability in various domains}

On a bounded domain the vorticity cannot escape to infinity and the sign condition becomes unnecessary. Marchioro and Pulvirenti observed this for stationary planar Euler flows \cite{marchioro1985}. Burton \cite{burton2005global} established
a variational stability criterion for steady vorticities that strictly maximize or minimize the kinetic
energy within their rearrangement class. More recently, in a finite channel, Wang and Wang
\cite{Wang2026} constructed a family of steady vortex patches. Wang \cite{wang2025disk} proved orbital stability, up to rotations, of a class of steady flows in a disk, including the truncated Lamb dipole.

\subsection{Organization of the paper.} 
The paper is organized as follows. In Section \ref{sec:Preliminaries and the Minimization Problem}, we establish a conservation test, the fundamental energy estimates, properties of $I_{\mu,\lambda}$, and the structure of minimizers. Next, Section \ref{sec:existence of minimizer} focuses on the existence of a minimizer. With the existence of minimizers established, Section \ref{sec:a general convergence theorem} enhances our understanding of the minimization problem and proves a general convergence theorem. Finally, Section \ref{sec:stability} proves both assertions of Theorem \ref{thm:stable wrt minimizer}: that every minimizer is a Sadovskii vortex, and that the set of minimizers is Lyapunov stable.


\subsection*{Acknowledgments}
The author thanks his supervisor, Professor Chenyun Luo, for his help during the research, and gratefully acknowledges support from Hong Kong RGC Grant CUHK--14301225. 

\subsection*{AI Declarations}
During the preparation of this work, the authors used Deepseek-V4.1-Flash for proofreading. All mathematical ideas are the authors' own; the authors independently verified and take full responsibility for all arguments and results in the paper.

\subsection*{Data Statement}
Data sharing is not applicable to this article as no datasets were generated or analyzed during the current study.

\section{Preliminaries and the Minimization Problem}\label{sec:Preliminaries and the Minimization Problem}

We begin with a conservation test for $\S$ (Lemma \ref{lem:conservation test}), which shows that the impulse is conserved (Corollary \ref{cor:conservation quantities}). Section \ref{sec:estimate for kinetic energy} then establishes the estimates for the Green's function, the stream function and the kinetic energy (Propositions \ref{prop:estimate for green's function} and \ref{prop:estimate for kinetic energy}), which are used throughout the paper. These give the exact criterion for the sign of \(I_{\mu,\lambda}\) (Proposition \ref{prop:propoties of I_mu}): the threshold is explicit for \(p>2\) and for \((p,\kappa)=(2,2)\), while for \(1<p<2\) an explicit upper bound for \(C_{p,\kappa}\) is given in
Remark \ref{rem:upper bound for C}. This adopts the idea of Proposition 2.6 in \cite{dong2026massconstrainedsteadyvortices2d}; in contrast to \cite[Lemma 2.3]{abe2022stability}, the lack of scaling invariance leaves only this restricted range of $\lambda$. Finally, we derive the general structure of minimizers (Proposition \ref{prop:general structure}) and their compact support (Proposition \ref{prop:compactly support of minimizer}).

\subsection{Conservation analysis}

At the beginning of the study, the identification of conserved quantities is of great importance. In the penalized method, the conserved quantity built into the admissible space is the impulse, which is constrained to equal $\mu$.
\begin{lem}\label{lem:conservation test}
    Let $\varphi\in C^2([0,H_0])$ and let $\omega$ be a classical solution to \eqref{eqn:vorticity equation}. Then, for every $t$,
    \begin{align*}
        \frac{d}{dt}\int_\S\varphi(x_2)\,\omega\,dx=-\int_\S\varphi''(x_2)\,\partial_1\psi\,\partial_2\psi\,dx .
    \end{align*}
\end{lem} 
\begin{proof} 
    By direct computation,
    \begin{align*}
        \frac{d}{dt} \int_\S\varphi(x_2)\,\omega\,dx &= -\int_\S\varphi(x_2)u\cdot\nabla\omega\,dx = \int_{\S} \div(\varphi u)\omega \ dx = \int_{\S} \varphi'(x_2) u_2 \omega \ dx, \\
        & = \int_{\S} \varphi'(x_2) \p_1\psi (\Delta\psi) \ dx = \int_{\S} \varphi'(x_2) \left( \p_2(\p_1\psi \p_2\psi ) +\frac{1}{2}\p_1\left( (\p_1\psi)^2 - (\p_2\psi)^2 \right) \right) \ dx, \\
        & =-\int_{\S} \varphi''(x_2)\,\partial_1\psi\,\partial_2\psi\,dx.
    \end{align*}
\end{proof}

With Lemma \ref{lem:conservation test} at hand, we have the following observation.

\begin{cor}\label{cor:conservation quantities}
    Along every classical solution with nonnegative initial data, the impulse $\int_\S x_2\omega \ dx$ is conserved.
\end{cor}
\begin{proof}
    The conservation of the impulse follows from Lemma \ref{lem:conservation test} with $\varphi(x_2)=x_2$.
    
\end{proof}



\subsection{Green's function and a priori estimates}\label{sec:estimate for kinetic energy}

In this subsection, we first present global and far-field estimates for the Green function \(G\) (Proposition \ref{prop:estimate for green's function}), and then, based on these estimates, obtain estimates for the stream function \(\psi\) defined in \eqref{def:stream function} and for multiple integrals with \(G\) as the integral kernel. Compared with directly borrowing the estimates in \cite{abe2025existence}, the estimates presented in this section are more consistent with the geometric properties of the Green function on the strip, namely, being controlled by \(\sin^{\alpha}\!\left(\frac{\pi}{H_0}x_2\right)\).

\begin{prop}\label{prop:estimate for green's function}
    The following estimates hold for $\alpha\in(0,1]$.
    \begin{align}
        \forall \  x,y \in \S &: G(x,y)\lesssim_{\alpha}H_0^{2\alpha}\sin^{\alpha}(\frac{\pi}{H_0}x_2)\sin^\alpha(\frac{\pi}{H_0}y_2)|x-y|^{-2\alpha}, \label{ineq:global green's function estimate}\\
        \forall \ |x_1-y_1|\geq \frac{2H_0}{\pi} &: G(x,y)\lesssim_{\alpha} \sin^{\alpha}(\frac{\pi}{H_0}x_2)\sin^\alpha(\frac{\pi}{H_0}y_2) \exp( -\frac{\alpha\pi}{H_0}|x_1-y_1| ). \label{ineq:farfield green's function estimate} \\
        \forall x,y\in \S &: G(x,y) \geq \frac{1}{8\pi}\sin(\frac{\pi}{H_0}x_2)\sin(\frac{\pi}{H_0}y_2)\cosh(\frac{\pi}{2H_0}(x_1-y_1))^{-2}. \label{ineq:lower bound for green's function}
    \end{align}
\end{prop}
\begin{proof}
    Since $0<\ln(1+t)\lesssim_{\alpha}t^\alpha$ for any $\alpha\in(0,1]$,
    \begin{align*}
        0<G(x,y) \lesssim_{\alpha} \frac{\sin^{\alpha}(\frac{\pi}{H_0}x_2)\sin^\alpha(\frac{\pi}{H_0}y_2)}{\left( \sinh(\frac{\pi}{2H_0}(x_1-y_1))^2+\sin(\frac{\pi}{2H_0}(x_2-y_2))^2 \right)^{\alpha}}.
    \end{align*}
    Since 
    \begin{align*}
        \frac{\pi^2}{16H_0^2} |x-y|^2 & \leq \frac{\pi^2}{4H_0^2} \left(
        (x_1-y_1)^2 +\frac{1}{4} (x_2-y_2)^2  \right) , \\
        & \leq \sinh(\frac{\pi}{2H_0}(x_1-y_1))^2+\sin(\frac{\pi}{2H_0}(x_2-y_2))^2,
    \end{align*}
    this gives the estimate \eqref{ineq:global green's function estimate}. Meanwhile, as $|x_1-y_1|\geq \frac{2H_0}{\pi}$, 
    \begin{align*}
        \frac{1}{9}\exp(\frac{\pi}{H_0}|x_1-y_1|) & \leq  
        \frac{1}{4}\exp(\frac{\pi}{H_0}|x_1-y_1|)\left( \frac{\frac{\pi}{H_0}|x_1-y_1|}{1+\frac{\pi}{H_0}|x_1-y_1|} \right)^2, \\
        & \leq \frac{1}{4}\exp(\frac{\pi}{H_0}|x_1-y_1|)\left( 1-\exp(-\frac{\pi}{H_0}|x_1-y_1|) \right)^2,\\
        & = \sinh(\frac{\pi}{2H_0}(x_1-y_1))^2, \\
        & \leq \sinh(\frac{\pi}{2H_0}(x_1-y_1))^2+\sin(\frac{\pi}{2H_0}(x_2-y_2))^2,
    \end{align*}
    this gives the far-field estimate \eqref{ineq:farfield green's function estimate}. Finally, recall \eqref{def:green's function for strip} together with \(\log(1+t)\ge t/2\) for \(0\le t\le1\) and \(\sinh^2(\frac{\pi}{2H_0}(x_1-y_1))+1=\cosh^2(\frac{\pi}{2H_0}(x_1-y_1))\),
    \begin{align*}
    G(x,y) & \geq \frac{1}{4\pi}\ln\Big(1+\frac{\sin(\frac{\pi}{H_0}x_2)\sin(\frac{\pi}{H_0}y_2)}{\sinh(\frac{\pi}{2H_0}(x_1-y_1))^2+1}\Big), \\
    & = \frac{1}{4\pi}\ln\Big(1+\sin(\frac{\pi}{H_0}x_2)\sin(\frac{\pi}{H_0}y_2)\cosh(\frac{\pi}{2H_0}(x_1-y_1))^{-2}\Big), \\
    & \geq \frac{1}{8\pi}\sin(\frac{\pi}{H_0}x_2)\sin(\frac{\pi}{H_0}y_2)\cosh(\frac{\pi}{2H_0}(x_1-y_1))^{-2}.
\end{align*}
    
\end{proof}

In general, we write $G(x,y)\lesssim_{\alpha} \sin^{\alpha}(\frac{\pi}{H_0}x_2)\sin^\alpha(\frac{\pi}{H_0}y_2) U^\alpha(x,y)$, where $U(x,y)=|x-y|^{-2}$ in the global estimate and $U(x,y)=\exp(-\frac{\pi}{H_0}|x_1-y_1|)$ in the far-field estimate.

\begin{prop}\label{prop:estimate for psedo impulse}
    Let $1<r\leq p< \infty$. For any $\omega\in L^{p}\cap L_*^1(\S)$, 
    \begin{align}
        \|\sin(\frac{\pi}{H_0}x_2)^\alpha\omega \|_{L^r} \leq \|\omega\|_{L_*^1}^\alpha \|\omega\|_{L^p}^{1-\alpha}, && \alpha=\frac{p-r}{r(p-1)}. \label{ineq:interpolation estimate}
    \end{align}
\end{prop}
\begin{proof}
    By Hölder's inequality,
    \begin{align*}
        \int_{\S} |\sin(\frac{\pi}{H_0}x_2)^\alpha\omega(x)|^{r} \ dx
        & =\int_{\S} |\sin(\frac{\pi}{H_0}x_2)\omega(x)|^{\alpha r} |\omega(x)|^{(1-\alpha)r} \ dx, \\
        & \leq \|\omega\|_{L_*^1}^{\alpha r} \|\omega\|_{L^p}^{(1-\alpha)r}
    \end{align*}
    By taking the $1/r$-th power of both sides, \eqref{ineq:interpolation estimate} follows.
    
\end{proof}

\begin{prop}\label{prop:estimate for kinetic energy}
    The following estimates hold for $\omega,\eta \in L^p \cap L^1_*(\S)$:
    \begin{align}
        & |\psi(x)| \lesssim_{\alpha,H_0} \sin^\alpha(\frac{\pi}{H_0}x_2)\|\omega\|_{L_*^1}^\alpha \|\omega\|_{L^p}^{1-\alpha}, \label{ineq:estimate of stream fct} \\
        & \left|\int_\S\int_\S G(x,y)\omega(x)\eta(y) \ dxdy \right| \lesssim_{\beta,H_0} \|\omega\|_{L_*^1}^\beta \|\omega\|_{L^p}^{1-\beta}\|\eta\|_{L_*^1}^\beta \|\eta\|_{L^p}^{1-\beta}. \label{ineq:estimate of energy crossing term}
    \end{align}
    where 
    \begin{align*}
        \alpha\in\left(0,\frac{p-1}{2p-1}\right), \beta\in\left(\max\left\{0,\frac{p-2}{2(p-1)}\right\}, \frac{2(p-1)}{3p-2}\right).
    \end{align*}
\end{prop}
\begin{proof}
    For any $L>\frac{2H_0}{\pi}$, define 
    \begin{align*}
        h_{\alpha}(x) & :=\int_{|x_1-y_1|\leq L} G(x,y) |\omega(y)| \ dy, \\
        & \lesssim_{\alpha,H_0}  \sin^{\alpha}(\frac{\pi}{H_0}x_2) \int_{|x_1-y_1|\leq L}\sin^\alpha(\frac{\pi}{H_0}y_2) |\omega(y)| U^\alpha(x,y) \ dy,\\
        & = \sin^{\alpha}(\frac{\pi}{H_0}x_2) \int_{|x_1-y_1|\leq \frac{2H_0}{\pi}}+\int_{\frac{2H_0}{\pi}<|x_1-y_1|\leq L} \sin^\alpha(\frac{\pi}{H_0}y_2) |\omega(y)| U^\alpha(x,y) \ dy, \\
        & := \sin^{\alpha}(\frac{\pi}{H_0}x_2) \left( h_{1,\alpha}(x) + h_{2,\alpha}(x) \right).
    \end{align*}
    Using the upper bound \eqref{ineq:global green's function estimate},
    \begin{align*}
        h_{1,\alpha}(x) \leq  \int_{|x-y|\leq \sqrt{2}H_0} \sin^\alpha(\frac{\pi}{H_0}y_2)|x-y|^{-2\alpha} |\omega(y)| \ dy.
    \end{align*}
    Take $r>1$ such that $\alpha=\frac{p-r}{r(p-1)}$, let $s>1$ such that $1/s+1/r=1$. By Hölder's inequality and \eqref{ineq:interpolation estimate},
    \begin{align*}
        h_{1,\alpha}(x) & \leq  \int_{|x-y|\leq \sqrt{2}H_0} \sin^\alpha(\frac{\pi}{H_0}y_2)|x-y|^{-2\alpha} |\omega(y)| \ dy, \\
        & \leq \|\sin(\frac{\pi}{H_0}y_2)^\alpha\omega \|_{L^r}\left( \int_{|x-y|\leq \sqrt{2}H_0} |x-y|^{-2\alpha s} \ dy \right)^{1/s}, \\
        & \lesssim_{H_0}  \|\omega\|_{L_*^1}^\alpha \|\omega\|_{L^p}^{1-\alpha},
    \end{align*}
    where the last inequality comes from the assumption $\alpha<\frac{p-1}{2p-1}$, which implies $-2\alpha s+ 1>-1$. Meanwhile, by \eqref{ineq:farfield green's function estimate}
    \begin{align*}
        h_{2,\alpha}(x) & \leq \int_{\frac{2H_0}{\pi}<|x_1-y_1|\leq L} \sin^\alpha(\frac{\pi}{H_0}y_2)|\omega(y)|\exp(-\frac{\alpha\pi}{H_0}|x_1-y_1|) \ dy, \\
        & \leq \|\omega\|_{L_*^1}^\alpha \|\omega\|_{L^p}^{1-\alpha}\left( \int_{|x_1-y_1|\leq L} \exp(-\frac{\alpha s \pi}{H_0}|x_1-y_1|) \ dy \right)^{1/s}, \\
        & \lesssim_{H_0} \|\omega\|_{L_*^1}^\alpha \|\omega\|_{L^p}^{1-\alpha}\left( \int_0^{\infty} \exp(-\frac{\alpha s \pi}{H_0}y_1) \ dy_1 \right)^{1/s}, \\
        & \lesssim_{\alpha,H_0} \|\omega\|_{L_*^1}^\alpha \|\omega\|_{L^p}^{1-\alpha}.
    \end{align*}
    Thus, by \eqref{ineq:farfield green's function estimate},
    \begin{align*}
        |\psi(x)| & \leq h_{\alpha}(x) + \int_{|x_1-y_1|>L} \sin(\frac{\pi}{H_0}x_2)\sin(\frac{\pi}{H_0}y_2)|\omega(y)| \exp( -\frac{\pi}{H_0}|x_1-y_1| ) \ dy, \\
        & \lesssim_{\alpha,H_0} \sin^{\alpha}(\frac{\pi}{H_0}x_2) \|\omega\|_{L_*^1}^\alpha \|\omega\|_{L^p}^{1-\alpha} + \sin(\frac{\pi}{H_0}x_2)\|\omega\|_{L_*^1}\exp( -\frac{\pi}{H_0}L ).
    \end{align*}
    The estimate \eqref{ineq:estimate of stream fct} can be concluded by passing $L\to \infty$. 
    
    As for the estimate \eqref{ineq:estimate of energy crossing term}, let $\beta=\frac{p-r}{r(p-1)}$ and $\frac{1}{r}+\frac{1}{s}=1$,
    \begin{align*}
        \iint_{|x_1-y_1|\leq L} & G(x,y)|\omega(x)||\eta(y)| \ dxdy  \\
        & \lesssim_{\beta,H_0}  \int_{\S} \sin^{\beta}(\frac{\pi}{H_0}x_2) |\eta(x)|  \left( h_{1,\beta}(x) + h_{2,\beta}(x) \right) \ dx, \\
        & \leq \|\sin^{\beta}(\frac{\pi}{H_0}x_2) \eta\|_{L^r}\left( \|h_{1,\beta}\|_{L^s} + \|h_{2,\beta}\|_{L^s} \right).
    \end{align*}
    Define kernels 
    \begin{align*}
        K_1(y)=|y|^{-2\beta}\textbf{1}_{|y_1|\leq \frac{2H_0}{\pi}}, && K_2(y)=\exp(-\frac{\beta\pi}{H_0}|y_1|)\textbf{1}_{\frac{2H_0}{\pi}<|y_1|\leq L}.
    \end{align*}
    Therefore, by estimates \eqref{ineq:global green's function estimate} and \eqref{ineq:farfield green's function estimate}, it is possible to set $U^\beta(x,y)=|x-y|^{-2\beta}$ and $\exp(-\frac{\beta\pi}{H_0}|x_1-y_1|)$ for $h_1$ and $h_2$ respectively, 
    \begin{align*}
        h_{1,\beta}(x) & = \int_{|x_1-y_1|\leq \frac{2H_0}{\pi}}\sin^\beta(\frac{\pi}{H_0}y_2) |\omega(y)| |x-y|^{-2\beta} \ dy = \left(\sin^\beta(\frac{\pi}{H_0}\cdot_2)|\omega(\cdot)| \ast K_1 \right) (x), \\
        h_{2,\beta}(x) & = \int_{\frac{2H_0}{\pi}<|x_1-y_1|\leq L}\sin^\beta(\frac{\pi}{H_0}y_2) |\omega(y)| \exp(-\frac{\beta\pi}{H_0}|x_1-y_1|) \ dy = \left(\sin^\beta(\frac{\pi}{H_0}\cdot_2)|\omega(\cdot)| \ast K_2 \right) (x).
    \end{align*}
    Consider the parameter
    \begin{align*}
        t=\frac{p}{2(p-1)(1-\beta)},
    \end{align*}
    such that $1+1/s=1/r+1/t$. By $\beta>\frac{p-2}{2p-2}$, we also have $t>1$, and it is possible to apply Young's convolution inequality, so that 
    \begin{align*}
        \iint_{|x_1-y_1|\leq L} & G(x,y)|\omega(x)||\eta(y)| \ dxdy \\
        & \lesssim_{\beta,H_0}  \|\sin^{\beta}(\frac{\pi}{H_0}x_2) \eta\|_{L^r}\|\sin^{\beta}(\frac{\pi}{H_0}x_2) \omega\|_{L^r}\left( \|K_1\|_{L^t} + \|K_2\|_{L^t} \right), \\
        & \leq \|\omega\|_{L_*^1}^\beta \|\omega\|_{L^p}^{1-\beta}\|\eta\|_{L_*^1}^\beta \|\eta\|_{L^p}^{1-\beta} \left( \|K_1\|_{L^t} + \|K_2\|_{L^t} \right).
    \end{align*}
    Since $\beta<\frac{2(p-1)}{3p-2}$, then $-2\beta t+1>-1$
    \begin{align*}
        \|K_1\|_{L^t}^t=\int_{|y_1|\leq \frac{2H_0}{\pi}}|y|^{-2\beta t} dy \leq \int_{|y|\leq \sqrt{2}H_0}|y|^{-2\beta t} dy \leq C(H_0),
    \end{align*}
    and 
    \begin{align*}
        \|K_2\|_{L^t}^t\leq 2H_0 \int_0^{L} \exp(-\frac{{\beta} t \pi}{H_0} y_1) \ dy_1 \leq 2H_0 \int_0^{\infty} \exp(-\frac{\beta t \pi}{H_0} y_1) \ dy_1 \leq C(H_0).
    \end{align*}
    Hence, as $L\ge 2H_0/\pi$, by \eqref{ineq:farfield green's function estimate},
    \begin{align*}
        \left|\int_\S\int_\S G(x,y)\omega(x)\eta(y) \ dxdy \right| & \lesssim_{\beta,H_0}  \|\omega\|_{L_*^1}^\beta \|\omega\|_{L^p}^{1-\beta}\|\eta\|_{L_*^1}^\beta \|\eta\|_{L^p}^{1-\beta} \\
        & \hspace{0.2 cm} + \iint_{|x_1-y_1|>L} \sin(\frac{\pi}{H_0}x_2)\sin(\frac{\pi}{H_0}y_2)|\omega(x)||\eta(y)| \exp( -\frac{\pi}{H_0}|x_1-y_1| ) \ dx\,dy, \\
        & \lesssim_{\beta,H_0}  \|\omega\|_{L_*^1}^\beta \|\omega\|_{L^p}^{1-\beta}\|\eta\|_{L_*^1}^\beta \|\eta\|_{L^p}^{1-\beta} + \|\omega\|_{L_*^1}\|\eta\|_{L_*^1}\exp( -\frac{\pi}{H_0}L )
    \end{align*}
    The estimate \eqref{ineq:estimate of energy crossing term} can be concluded by passing $L\to \infty$.
    
\end{proof}

\begin{remark}\label{remark:optimal choice of beta}
    The upper bound to $\beta$ is optimal. Let $0<\rho \ll H_0$, $x_0=(0,2\rho)$ and $\omega=\eta=\textbf{1}_{B(x_0,\rho)}$. Noting that as $\rho \ll H_0$,
    \begin{align*}
        G(x,y)=G_H(x,y)+O(\rho^2/H_0^2),
    \end{align*}
    where $G_H$ represent the Green's function to the upper half plane. Then $\|\omega\|_{L^p}=C_1\rho^{\frac{2}{p}}$, $\|\omega\|_{L_*^1}=C_2H_0^{-1}\rho^{3}$ and $\int\int G\omega\omega = C_3 \rho^4$,
    plug these estimates in \eqref{ineq:estimate of energy crossing term}, the power of $\rho$ should satisfy 
    $6\beta+\frac4p(1-\beta)\le4$, which is equivalent with $\beta\le\frac{2(p-1)}{3p-2}$.
\end{remark}

These estimates, while elementary, are fundamental for the rest of the paper. They not only provide uniform bounds for general minimizing sequences (as will be seen in Remark \ref{remark:uniformly bounded}) but also serve as the workhorse for controlling error terms in convergence arguments, such as the proofs of Corollary \ref{cor:existence of minimizer} and Theorem \ref{thm:stable wrt minimizer}.

In what follows, we prove that the functional $E$ defined in \eqref{def:penalized functional} is indeed the kinetic energy; this will be the source of the conservation of the penalized energy over time in Theorem \ref{thm:stable wrt minimizer}.

\begin{prop}\label{prop:kinetic energy and stream function, and decay} Let $\omega\in L^p \cap L^1_*(\S)$. The stream function \eqref{def:stream function} satisfies
\begin{align}
    E[\omega]=\frac{1}{2}\|\nabla\psi\|_2^2, \label{eqn:kinetic energy and stream fct} \\
    \psi \rightarrow 0, \tt{ as } |x_1|\rightarrow \infty. \label{eqn:decay of stream function}
\end{align}
\end{prop}
\begin{proof} 
Proposition 2.6 of \cite{abe2025existence} proves the corresponding decay under the assumption $\omega\in L^p(\mathbb{R}^2_+)$ and $x_2\omega\in L^1(\mathbb{R}^2_+)$, which is not assumed for a general $\omega\in L^p\cap L^1_*(\S)$. Instead, take a compactly supported approximation $\{\omega_n\}$ such that $|\omega_n|\leq|\omega|$ and $\omega_n$ converges to $\omega$ in $\|\cdot\|_{L^1_*(\mathcal S)}+\|\cdot\|_p$-norm. Let $\alpha$ be the parameter chosen in \eqref{ineq:estimate of stream fct}. For any $\varepsilon>0$, take $N$ large enough such that
$$\|\omega-\omega_N\|_{L^1_*(\mathcal S)}^{\alpha} \|\omega-\omega_N\|_{L^p(\mathcal S)}^{1-\alpha} \leq \varepsilon .$$
Since $\omega_N$ is compactly supported, there exists $M=M(N)>0$ such that $\operatorname{supp}\omega_N\subseteq[-M,M]\times(0,H_0)$. Hence, for $|x_1|$ sufficiently large, we have $|x_1-y_1|\geq 2H_0/\pi$ for every $y\in\operatorname{supp}\omega_N$. Recall the estimate \eqref{ineq:estimate of stream fct} for $\omega-\omega_N$, for any $x\in\S$
\begin{align*}
    |\psi_{\omega-\omega_N}(x)| &\lesssim_{\alpha,H_0} \sin^\alpha\left(\frac{\pi x_2}{H_0}\right) \|\omega-\omega_N\|_{L^1_*(\mathcal S)}^{\alpha} \|\omega-\omega_N\|_{L^p(\mathcal S)}^{1-\alpha} \\ &\lesssim \varepsilon.
\end{align*}
uniformly in $x$, where we used $\sin^\alpha(\pi x_2/H_0)\leq1$. Next, using far-field Green's function estimate \eqref{ineq:farfield green's function estimate}, we have, for $|x_1-y_1|\geq 2H_0/\pi$,
\begin{align*}
    G(x,y)\lesssim \sin\left(\frac{\pi x_2}{H_0}\right) \sin\left(\frac{\pi y_2}{H_0}\right) \exp\left(-\frac{\pi}{H_0}|x_1-y_1|\right).
\end{align*}
Thus, as $|x_1|\to\infty$,
\begin{align*}
    |\psi_{\omega_N}(x)| &\leq \int_{\mathcal S}G(x,y)|\omega_N(y)|\,dy \\ &\lesssim \sin\left(\frac{\pi x_2}{H_0}\right) \int_{\operatorname{supp}\omega_N} \sin\left(\frac{\pi y_2}{H_0}\right) \exp\left(-\frac{\pi}{H_0}|x_1-y_1|\right)|\omega_N(y)|\,dy \\ &\leq \exp\left( -\frac{\pi}{H_0}(|x_1|-M) \right)\|\omega_N\|_{L^1_*(\mathcal S)} \to 0,
\end{align*}
which is uniformly in $x_2\in(0,H_0)$. Combining the two estimates, for this fixed $N$ we obtain
\[
|\psi(x)|
\le |\psi_{\omega-\omega_N}(x)|+|\psi_{\omega_N}(x)|
\lesssim_{\alpha,H_0}
\varepsilon+
\exp\left(-\frac{\pi}{H_0}(|x_1|-M)\right)
\|\omega_N\|_{L^1_*(\mathcal S)}
\]
for all sufficiently large $|x_1|$, uniformly in $x_2\in(0,H_0)$. Hence
\[
\limsup_{|x_1|\to\infty}\ \sup_{x_2\in(0,H_0)}|\psi(x)|
\lesssim_{\alpha,H_0}\varepsilon .
\]
Since $\varepsilon>0$ was arbitrary, letting $\varepsilon\to0$ gives
\begin{align*}
    \sup_{|x_1|\geq L}|\psi(x)|\to0
    \qquad\text{as }L\to\infty,
\end{align*}
which proves \eqref{eqn:decay of stream function}. As for \eqref{eqn:kinetic energy and stream fct}, define $\varphi_R(x) = \chi\left(\frac{x_1}{R}\right)$
, where $\chi$ is smooth and
\begin{align*}
    \chi(x_1) = 1 \ \forall |x_1| \le 1, \tt{ and } \chi(x_1) = 0 \ \forall \ |x_1| \geq  2.
\end{align*}
Since $\psi|_{\p\S}=0$, testing $\varphi_R\psi$ against $-\Delta\psi=\omega$ and integrating by parts gives
\begin{align*}
    \int_{\S} \omega(x)\psi(x)\varphi_R(x) \ dx 
    & = \int_{\S} |\nabla \psi(x)|^2 \varphi_R(x) \ dx + \frac{1}{2} \int_{\S} \nabla (|\psi(x)|^2) \cdot \nabla \varphi_R(x) \ dx \\
    &= \int_{\S} |\nabla \psi(x)|^2 \varphi_R(x) \ dx - \frac{1}{2} \int_{\S} |\psi(x)|^2 \Delta \varphi_R(x) \ dx.
\end{align*}
Since \(\psi(x)\) is bounded and vanishes as \(|x_1| \to \infty\), letting $R\to \infty$ implies \eqref{eqn:kinetic energy and stream fct}.

\end{proof}

\subsection{Properties of $I_{\mu,\lambda}$}

Next, we shall prove that $I_{\mu,\lambda}$ is negative for a suitable class of parameters $\lambda$.  In contrast to Lemma 2.3 in \cite{abe2022stability}, where $\tilde{I}_{\mu,\lambda}<0$ for all positive $\mu$ and $\lambda$, we can only prove the negativity for suitably large $\lambda$.

\begin{prop}\label{prop:propoties of I_mu} Let $(p,\kappa)$ satisfy \eqref{def:choice of p,kappa}. Recall the definition of $I_{\mu,\lambda}=I_{\mu,\lambda}(p,\kappa)$ in \eqref{def:minimizing problem}. We then have
    \begin{align}
        & I_{0, \lambda}=0, && \text{ for any $\lambda>0$}, \label{eqn:I_0}
    \end{align}
    and for any $\mu>0$,
    \begin{align}
        & I_{\mu, \lambda}>-\infty, && \text{ for any } \lambda>0 ,\label{eqn:I_mu is finite}\\
        & I_{\mu, \lambda}<0, && \text{ if and only if } \lambda > \mu^{\kappa-2}H_0^{\,2-3\kappa+\frac{2\kappa}{p}} \kappa^{-1} C_{p,\kappa} ,\label{ineq:negativity of I_mu}
    \end{align}
    where $C_{p,\kappa}$ is defined in the proof below. In particular, 
    \begin{align*}
        C_{2,2}=2\pi^2; && C_{p,\kappa}=C_{p,p}=0 \quad \text{for all } p>2.
    \end{align*}
\end{prop}
\begin{proof}
The property \eqref{eqn:I_0} is trivial since $K_0=\{0\}$. 

Recall the estimate \eqref{ineq:estimate of energy crossing term} and the choice of $(p,\kappa)$, one always has $\frac{2(p-1)}{3p-2} > 1-\frac{\kappa}{2}$, so that there exists $\beta$ such that $2(1-\beta)< \kappa$. For any $\omega\in K_\mu$, the Young's inequality tells
\begin{align*}
    E_{\lambda}[\omega]&\lesssim_{\beta,H_0} \|\omega\|_{L_*^1}^{2\beta} \|\omega\|_{L^p}^{2-2\beta}-\frac{1}{\kappa\lambda}\|\omega\|_{L^p}^{\kappa}, \\
    &\lesssim_{\beta,H_0} \eps^{r} \|\omega\|_{L_*^1}^{2\beta r} +\eps^{-s}\|\omega\|_{L^p}^{2(1-\beta)s}-\frac{1}{\kappa \lambda} \|\omega\|_{L^p}^{\kappa},
\end{align*}
where $\frac{1}{r}+\frac{1}{s}=1, \eps>0$, and $s:=\frac{\kappa}{2(1-\beta)}>1$. In this case, choosing $\eps=(\kappa\lambda)^{\frac{2(1-\beta)}{\kappa}}$, we have
\begin{align*}
    E_{\lambda}[\omega] \lesssim_{\beta,H_0} \lambda^{\frac{r}{s}} \|\omega\|_{L_*^1}^{2\beta r}=\lambda^{\frac{2(1-\beta)}{\kappa-2(1-\beta)}}\|\omega\|_{L_*^1}^{\frac{2\beta\kappa}{\kappa-2(1-\beta)}}.
\end{align*}
Therefore,
\begin{align}
    \begin{aligned}
        I_{\mu,\lambda} = \inf_{\omega\in K_{\mu}}\big\{-E_{\lambda}[\omega ]\big\} 
        & \geq - C(\beta,H_0) \lambda^{\frac{2(1-\beta)}{\kappa-2(1-\beta)}}\|\omega\|_{L_*^1}^{\frac{2\beta\kappa}{\kappa-2(1-\beta)}}, \\
        & \geq -C(\beta,H_0) \lambda^{\frac{2(1-\beta)}{\kappa-2(1-\beta)}} \mu^{\frac{2\beta\kappa}{\kappa-2(1-\beta)}} > -\infty. 
    \end{aligned}\label{ineq:lower bound of I_mu}
\end{align}
This verifies \eqref{eqn:I_mu is finite}. To prove the criterion \eqref{ineq:negativity of I_mu}, note that
\begin{align*}
    I_{\mu,\lambda}<0 \Leftrightarrow \lambda >\kappa^{-1} \inf_{\omega\in K_{\mu}}\frac{\|\omega\|_{L^p}^\kappa}{E[\omega]},
\end{align*}
let $\Lambda(\mu,p,\kappa,H_0)=\inf_{\omega\in K_{\mu}}\frac{\|\omega\|_{L^p}^\kappa}{E[\omega]}$, we shall next plug the dependence of $\mu,H_0$ out.

\underline{Step 1: amplitude scaling.} Let \(a>0\). The bijective map
\(\omega\mapsto a\omega\) sends \(K_\mu\) onto \(K_{a\mu}\).
Since 
\[
E[a\omega]=a^2E[\omega],
\qquad
\|a\omega\|_{L^p(\mathcal S)}^\kappa
=a^\kappa\|\omega\|_{L^p(\mathcal S)}^\kappa.
\]
Thus
\[
\frac{\|a\omega\|_{L^p(\mathcal S)}^\kappa}{E[a\omega]}
=a^{\kappa-2}
\frac{\|\omega\|_{L^p(\mathcal S)}^\kappa}{E[\omega]},
\]
and taking the infimum over \(\omega\in K_\mu\) gives
\[
\Lambda(a\mu,p,\kappa,H_0)=a^{\kappa-2}\Lambda(\mu,p,\kappa,H_0).
\]
Taking \(a=\mu^{-1}\),
\begin{align}
    \Lambda(\mu,p,\kappa,H_0)=\mu^{\kappa-2}\Lambda(1,p,\kappa,H_0). \label{eqn:unified in mu}
\end{align}

\underline{Step 2: normalization of \(H_0\).} Let $G_1$ be green's function to $\S_1:=\R\times(0,1)$. By 
\eqref{def:green's function for strip},
\[
G(x,y)=G_1(x/H_0,y/H_0),\qquad x,y\in\mathcal S.
\]
For \(\omega\in K_\mu(p)\), define
\[
\tilde\omega(y):=H_0^2\omega(H_0y),\qquad y\in\mathcal S_1.
\]
Then \(\tilde\omega\ge0\), and with \(x=H_0y\),
\[
\int_{\mathcal S_1}y_2\tilde\omega(y)\,dy
=\int_{\mathcal S}\frac{x_2}{H_0}\,H_0^2\omega(x)\,\frac{dx}{H_0^2}
=\frac{\mu}{H_0}.
\]
Thus, \(\omega\mapsto\tilde\omega\) is a bijection between \(K_\mu(p)\) and the
admissible class on \(\mathcal S_1\) with impulse \(\mu/H_0\). By a simple change of variables, 
\begin{align*}
    E[\omega] =\frac12\int_{\mathcal S}\int_{\mathcal S} G(x,y)\omega(x)\omega(y)\,dx\,dy =\frac12\int_{\mathcal S_1}\int_{\mathcal S_1} G_1(y,z)\tilde\omega(y)\tilde\omega(z)\,dy\,dz :=E_1[\tilde\omega],
\end{align*}
where \(E_1\) is the kinetic energy computed on \(\mathcal S_1\). As for the \(L^p\)-norm,
\begin{align*}
    \|\tilde\omega\|_{L^p(\mathcal S_1)}^p =\int_{\mathcal S_1}H_0^{2p}|\omega(H_0y)|^p\,dy =H_0^{2p-2}\int_{\mathcal S}|\omega(x)|^p\,dx =H_0^{2p-2}\|\omega\|_{L^p(\mathcal S)}^p,
\end{align*}
hence
\begin{align*}
    \|\omega\|_{L^p(\mathcal S)}
=H_0^{-2+\frac2p}\|\tilde\omega\|_{L^p(\mathcal S_1)}.
\end{align*}
Consequently,
\begin{align}
    \Lambda(\mu,p,\kappa,H_0) =H_0^{-\kappa(2-\frac2p)}\Lambda(\mu/H_0,p,\kappa,1).\label{eqn:unified in H_0}
\end{align}
Combining \eqref{eqn:unified in mu} and \eqref{eqn:unified in H_0},
\begin{align*}
    \Lambda(\mu,p,\kappa,H_0) =\mu^{\kappa-2}H_0^{-\kappa(2-\frac2p)}H_0^{2-\kappa} \Lambda(1,p,\kappa,1):=\mu^{\kappa-2}H_0^{\,2-3\kappa+\frac{2\kappa}{p}}C_{p,\kappa}.
\end{align*}
We now compute \(C_{p,\kappa}\) in the two cases stated in the proposition. Let \(K_\mu^{(1)}(p)\) denote the admissible class on the unit strip
\(\mathcal S_1\), then
\begin{align*}
    C_{p,\kappa} =\Lambda(1,p,\kappa,1) =\inf_{\omega\in K_1^{(1)}(p)} \frac{\|\omega\|_{L^p(\mathcal S_1)}^\kappa}{E_1[\omega]}.
\end{align*}

\underline{Case \(p>2\).} By \eqref{def:choice of p,kappa}, \(\kappa=p\). For \(L>0\) set
\[
\Sigma_L:=(-L,L)\times(0,1),
\qquad
\omega_L:=\frac{1}{L}\mathbf 1_{\Sigma_L}\in K_1^{(1)}(p).
\]
Then
\[
\int_{\mathcal S_1}y_2\omega_L(y)\,dy=1,
\qquad
\|\omega_L\|_{L^p(\mathcal S_1)}^p=2L^{1-p}.
\]
Recall \eqref{ineq:lower bound for green's function} with \(H_0=1\), 
we integrate the Green's function $G_1$ for $\S_1$ over \(\Sigma_L\times\Sigma_L\),
\[
\int_{\Sigma_L}\int_{\Sigma_L}G_1(x,y)\,dxdy
\ge \frac{1}{8\pi}
\int_{\Sigma_L}\int_{\Sigma_L}
\sin(\pi x_2)\sin(\pi y_2)
\cosh^{-2}\Big(\frac{\pi}{2}(x_1-y_1)\Big)\,dxdy
=\frac{4}{\pi^5}\ln\cosh(\pi L).
\]
Hence
\[
E_1[\omega_L]
=\frac{1}{2L^2}\int_{\Sigma_L}\int_{\Sigma_L}G_1(x,y)\,dxdy
\ge \frac{2}{\pi^5L^2}\ln\cosh(\pi L)
\gtrsim \frac{1}{L}.
\]
Since \(p>2\),
\[
C_{p,p}
\le \frac{\|\omega_L\|_{L^p(\mathcal S_1)}^p}{E_1[\omega_L]}
\lesssim L^{2-p}\to0
\qquad \tt{ as } L\to\infty.
\]
Thus \(C_{p,p}=C_{p,\kappa}=0\).

\underline{Case \((p,\kappa)=(2,2)\).} Let \(\mu>0\) and \(H_0>0\). Let \(\omega\in K_\mu\) and \(\psi=\psi_\omega\) be its stream function. By
\eqref{eqn:kinetic energy and stream fct} and the Dirichlet Poincaré
inequality in the \(x_2\)-variable,
\begin{align*}
    2E[\omega]=\int_{\mathcal S}\omega\psi \le\|\omega\|_{L^2}\|\psi\|_{L^2} \le\frac{H_0}{\pi}\|\omega\|_{L^2}\|\nabla\psi\|_{L^2} =\frac{H_0}{\pi}\|\omega\|_{L^2}\sqrt{2E[\omega]},
\end{align*}
whence
\begin{align*}
    E[\omega]\le\frac{H_0^2}{2\pi^2}\|\omega\|_{L^2}^2.
\end{align*}
This gives $\Lambda(\mu,2,2,H_0)\ge\frac{2\pi^2}{H_0^2}$, which is $C_{2,2}\geq 2\pi^2$. In addition, let $\varphi\in C_c^\infty(\mathbb R)$, $\varphi\ge0$, and \(\int_{\mathbb R}\varphi=1\). Define $\omega_L\in K_\mu$ by
\begin{align*}
    \omega_L(x)=\omega_{L,1}(x_2)\,\varphi(x_1/L), \qquad \omega_{L,1}(x_2)=\frac{\pi\mu}{H_0^2L}\sin(\frac{\pi x_2}{H_0}).
\end{align*}
Denote $\psi_L$ by the stream function of $\omega_L$. Let \(\psi_{L,1}\in H^1(\mathbb R)\) be the unique solution of
\begin{align*}
    -\psi_{L,1}''(x_1)+\Big(\frac{\pi}{H_0}\Big)^2\psi_{L,1}(x_1) =\omega_{L,1}(x_1).
\end{align*}
Then \(\psi_{L,1}(x_1)\sin(\pi x_2/H_0)\) satisfies \(-\Delta(\cdot)=\omega_L\) in \(\mathcal S\) together with the Dirichlet boundary condition \(\psi=0\) on \(\partial\mathcal S\). By uniqueness of the
Dirichlet problem,
\[
\psi_L(x_1,x_2)=\psi_{L,1}(x_1)\sin(\frac{\pi x_2}{H_0}).
\]
Fourier transforming the one-dimensional equation in \(x_1\), we obtain
\[
\widehat{\psi}_{L,1}(\xi)
=\frac{\widehat{\omega}_{L,1}(\xi)}
{(\pi/H_0)^2+\xi^2},
\]
where \(\widehat{\cdot}\) denotes the unitary Fourier transform in \(x_1\).
Since \(\int_0^{H_0}\sin^2(\pi x_2/H_0)\,dx_2=H_0/2\), Parseval's identity
gives
\[
E[\omega_L]
=\frac12\int_{\mathcal S}\omega_L\psi_L
=\frac{H_0}{4}\int_{\mathbb R}\omega_{L,1}\psi_{L,1}\,dx_1
=\frac{H_0}{4}\int_{\mathbb R}
\frac{|\widehat{\omega}_{L,1}(\xi)|^2}{(\pi/H_0)^2+\xi^2}\,d\xi,
\]
and
\[
\|\omega_L\|_{L^2}^2
=\frac{H_0}{2}\int_{\mathbb R}\omega_{L,1}^2\,dx_1
=\frac{H_0}{2}\int_{\mathbb R}
|\widehat{\omega}_{L,1}(\xi)|^2\,d\xi.
\]
Since \(\widehat{\omega}_{L,1}(\xi)=\frac{\pi\mu}{H_0^2}\widehat\varphi(L\xi)\), changing
variables \(\eta=L\xi\) and using dominated convergence yields
\begin{align*}
    \frac{E[\omega_L]}{\|\omega_L\|_{L^2}^2} =\frac12 \frac{\displaystyle\int_{\mathbb R} \frac{|\widehat\varphi(\eta)|^2}{(\pi/H_0)^2+(\eta/L)^2}\,d\eta} {\displaystyle\int_{\mathbb R}|\widehat\varphi(\eta)|^2\,d\eta} \longrightarrow \frac{H_0^2}{2\pi^2}, \tt{ as } L\to \infty.
\end{align*}
This proves $\Lambda(\mu,2,2,H_0)=\frac{2\pi^2}{H_0^2}$ and hence $C_{2,2}=\Lambda(1,2,2,1)=2\pi^2$.

\end{proof} 

\begin{remark}[Minimizing Sequence is $L^p$ Bounded]\label{remark:uniformly bounded}
    Let $p,\kappa$ satisfy \eqref{def:choice of p,kappa}. For any $\omega\in K_\mu$, by \eqref{ineq:estimate of energy crossing term} and Young’s inequality
    \begin{align*}
        \frac{1}{\kappa \lambda}\|\omega\|_{p}^{\kappa}+E_{\lambda}[\omega]
        = E[\omega] \lesssim_{\beta,H_0} \|\omega\|_{L_*^1}^{2\beta} \|\omega\|_{L^p}^{2-2\beta}\lesssim_{\beta,H_0} \eps^{r} \|\omega\|_{L_*^1}^{2\beta r} +\eps^{-s}\|\omega\|_{L^p}^{2(1-\beta)s},
    \end{align*}
    where $\beta, r, s$ are parameters chosen in Proposition \ref{prop:propoties of I_mu}. Let $\eps=(2\kappa\lambda)^{\frac{1}{s}}$, we have 
    \begin{align*}
        \|\omega\|_{L^p}^{\kappa} & \lesssim_{\beta,H_0} \lambda^{\frac{\kappa}{\kappa-2(1-\beta)}}\|\omega\|_{L_*^1}^{\frac{2\beta\kappa}{\kappa-2(1-\beta)}} -2\kappa\lambda E_{\lambda}[\omega].
    \end{align*}

    Therefore, for any sequence $\{\omega_n\}$ satisfying $\omega_n\in K_{\mu_n}, \limsup\mu_n < \infty$, and $\liminf E_{\lambda}[{\omega_n}]\geq 0$, 
    \begin{align}
        \limsup_{n\rightarrow +\infty}\|\omega_n\|_{p} \lesssim_{\beta,H_0} \lambda^{\frac{1}{\kappa-2(1-\beta)}} \limsup_{n\to +\infty} \|\omega_n\|_{L_*^1}^{\frac{2\beta}{\kappa-2(1-\beta)}}\lesssim_{\beta,H_0} \lambda^{\frac{1}{\kappa-2(1-\beta)}} \limsup_{n\to+\infty} \mu_n^{\frac{2\beta}{\kappa-2(1-\beta)}}<+\infty. 
        \label{ineq:minimizing seq uniformly bounded}
    \end{align}
    In particular, if $\omega$ is a minimizer, then 
    \begin{align}
        \|\omega\|_{p} \lesssim_{\beta,H_0} \lambda^{\frac{1}{\kappa-2(1-\beta)}} \mu^{\frac{2\beta}{\kappa-2(1-\beta)}}. \label{ineq:minimizer uniformly bounded}
    \end{align}
\end{remark}

\begin{remark}\label{remark:non positivity of I}(Non-positivity of $I_{\mu,\lambda}$).
    For any $\mu,\lambda>0$, consider the sequence 
    \begin{align*}
        \omega_n(x) = \frac{2\mu}{H_0^2 n}\, \mathbf 1_{(0,n)}(x_1)\, \mathbf 1_{(0,H_0)}(x_2),
    \end{align*}
    such that 
    \begin{align*}
        \int_\S x_2\omega_n(x)\,dx = \frac{2\mu}{H_0^2 }  \int_0^{H_0}x_2dx_2 = \frac{2\mu}{H_0^2 }\frac{H_0^2}{2} =\mu,
    \end{align*}
    and 
    \begin{align*}
        \|\omega_n\|_{L^p(S)} = \left(\frac{2\mu}{H_0^2 n}\right)(nH_0)^{1/p} = 2\mu H_0^{\frac{1}{p}-2}n^{\frac{1}{p}-1} \to 0.
    \end{align*}
    Thus, by estimate \eqref{ineq:estimate of energy crossing term}, $I_{\mu,\lambda}\leq {\limsup_{n}\left(-E_{\lambda}[\omega_n]\right)} = 0$.
\end{remark}
\begin{remark}[Upper bound for \(C_{p,\kappa}\)]
\label{rem:upper bound for C}
Let \(1<p<2\) and let \((p,\kappa)\) satisfy \eqref{def:choice of p,kappa}. Then
\begin{align*}
    C_{p,\kappa}\leq 2(2-\kappa+\tfrac{\kappa}{p})\pi^{\,3+\kappa-\frac{\kappa}{p}} \frac{x_{p,\kappa}^{1-\kappa+\frac{\kappa}{p}}}{\tanh(x_{p,\kappa})}
\end{align*}
where \(x_{p,\kappa}\) is the unique positive solution of
\begin{align*}
    x_{p,\kappa}\tanh( x_{p,\kappa} ) = (2-\kappa+\frac{\kappa}{p}) \ln( \cosh(x_{p,\kappa}) ).
\end{align*}
This observation follows the strategy of showing $C_{p,\kappa}=0$ for $p>2$. Recall the lower bound estimate \eqref{ineq:lower bound for green's function}. Fixing any $\mu>0$ and $L>0$ and setting $\Sigma=(-L,L)\times(0,H_0)$, we have
\begin{align*}
    \int_{\Sigma}\int_{\Sigma}  G(x,y) \ dxdy 
    & \geq  \frac{4}{\pi^5}H_0^{4}\ln( \cosh(\frac{\pi}{H_0}L) ).
\end{align*}
Let $\omega_{\Sigma}= c_0 \textbf{1}_{\Sigma} \in K_{\mu}$ with $c_0=\mu H_0^{-2} L^{-1}$, so that 
\begin{align*}
    \|\omega_{\Sigma}\|_{L^p}^{\kappa}=\left( \int_{\Sigma} c_0^{p} \ dx \right)^{\frac{\kappa}{p}} = c_0^{\kappa} |\Sigma|^{\frac{\kappa}{p}}= 2^{\frac{\kappa}{p}}c_0^{\kappa}H_0^{\frac{\kappa}{p}}L^{\frac{\kappa}{p}}.
\end{align*}
For any $\lambda>\lambda(L)$, which is defined by
\begin{align}
    \lambda(L):= 2\pi^5 H_0^{\frac{\kappa}{p}-2\kappa} \kappa^{-1} \mu^{\kappa-2} \frac{L^{2-\kappa+\frac{\kappa}{p}}}{\ln( \cosh(\frac{\pi}{H_0}L) )}. \label{ineq:lower bound for lambda with L}
\end{align}
By $2^{\frac{\kappa}{p}+1}<8$, we have
\begin{align*}
    E_{\lambda}[\omega_\Sigma] 
    & = \frac{c_0^2}{2} \left( \int_{\Sigma}\int_{\Sigma}G(x,y)dxdy - \frac{1}{\kappa \lambda}2^{\frac{\kappa}{p}+1}c_0^{\kappa-2}H_0^{\frac{\kappa}{p}}L^{\frac{\kappa}{p}} \right),\\
    & \geq  2c_0^2 H_0^4 \left( \frac{1}{\pi^5}\ln( \cosh(\frac{\pi}{H_0}L) ) - \frac{2}{\kappa \lambda} \mu^{\kappa-2} H_0^{-2\kappa+\frac{\kappa}{p}} L^{2-\kappa+\frac{\kappa}{p}} \right) >0,
\end{align*}
so that $I_{\mu,\lambda}<0$. By \eqref{ineq:negativity of I_mu} 
\begin{align*}
    C_{p,\kappa}\leq \kappa H_0^{3\kappa-\frac{2\kappa}{p}-2} \mu^{2-\kappa} \inf_{L>0}\lambda(L).
\end{align*}
Optimizing $\lambda(\cdot)$ over $(0,\infty)$ finishes the argument.
\end{remark}

\subsection{Structure of minimizer}
This subsection focuses on the structure of the minimizer \(\omega\in S_{\mu,\lambda}\). First, we derive the Euler–Lagrange equation satisfied by \(\omega\) (Proposition \ref{prop:general structure}); then, we prove the positivity of the Lagrange multiplier by different methods for \(\kappa\leq 2\) and \(\kappa>2\) respectively (Proposition \ref{prop:positive W}). Due to this positivity, we observe that the structure of \(\omega\in S_{\mu,\lambda}\) is exactly the same as that of the kinetic energy maximizers studied in \cite{abe2025existence}; hence \(\omega\) has compact support (Proposition \ref{prop:compactly support of minimizer}). This will serve as the basis for the subsequent discussion of further properties of \(I_{\mu,\lambda}\).

\begin{prop}[General structure of minimizers]
\label{prop:general structure}
    Let $(p,\kappa)$ satisfy \eqref{def:choice of p,kappa}, and let $\mu,\lambda>0$ with $I_{\mu,\lambda}<0$. Each minimizer $\omega\in S_{\mu,\lambda}$ satisfies
    \begin{equation}
    \label{eqn:general structure of minimizer}
    \omega^{p-1} = \lambda\|\omega\|_{L^p}^{p-\kappa}(\psi -W x_2)_+, \qquad 
    \psi (x) = \int_{\S}G(x,y)\omega (y) \ dy,
    \end{equation}
    for some constants $W \in \R$, uniquely determined by $\omega$.
\end{prop}
\begin{proof}
    The proof follows from a standard argument, e.g., \cite{friedman1982variational, friedman1981vortex} for vortex rings, and is a direct consequence of Proposition 2.5 in \cite{abe2022stability} but without the limitation on $L^1$-norm.

    Take an arbitrary minimizer $\omega \in S_{\mu,\lambda}$. By assumption $I_{\mu,\lambda}< 0$, the minimizer $\omega\not\equiv 0$. There exists a $\delta_{0} > 0$ such that 
    \begin{align*}
        |\{x\in \S \mid \omega \geq \delta_{0}\}|>0.
    \end{align*}
    Fix a compactly supported $h_{1}\in L^{\infty}(\S)$ such that $\spt h_{1}\subset \{\omega \geq \delta_{0}\}$ and
    \begin{align*}
        \int_{\S}x_2 h_{1}(x) \ dx = 1.
    \end{align*}
    Fix $\delta \in (0, \delta_{0})$. Let $h \in L^{\infty}(\S)$ have compact support such that $h \geq 0$ on $\{0 \leq \omega \leq \delta \}$. Define
    \begin{align*}
        \eta = h - \left(\int_{\S}x_2 h \ dx\right)h_{1},
    \end{align*}
    so that $\int x_2\eta  \ d x = 0$. On $\{\omega > \delta \}$, $\omega+\epsilon\eta\geq \delta-\epsilon\|\eta\|_{\infty}\geq 0$ for sufficiently small $\eps>0$. On $\{0\leq \omega\leq \delta\}$, $\omega+\epsilon\eta=\omega+\eps h \geq \omega\geq 0 $. Hence $\omega+\epsilon\eta\in K_\mu$ for small $\eps>0$. Since $\omega$ is a minimizer of \eqref{def:minimizing problem}, then
    \begin{align*}
        0\geq & \frac{d}{d\eps}\Bigg|_{\eps=0}E_{\lambda}[\omega+\eps\eta] = \int_{\S}\left(\psi-\frac{1}{\lambda} \|\omega\|_{L^p}^{\kappa-p} \omega^{p-1}\right)\eta \\
        = & \int_{\S}\left(\psi-\frac{1}{\lambda}\|\omega\|_{L^p}^{\kappa-p}\omega^{p-1}\right)\left(h - \left(\int_{\S}x_2 h \ dx\right)h_{1}\right), \\
        = & \int_{\S}\left(\psi-x_2W-\frac{1}{\lambda}\|\omega\|_{L^p}^{\kappa-p}\omega^{p-1}\right)h, \\
        = & \int_{\omega>\delta}+\int_{0\leq \omega \leq \delta}\left( \Psi-\frac{1}{\lambda}\|\omega\|_{L^p}^{\kappa-p}\omega^{p-1} \right)h,
    \end{align*}
    where we use $\Psi=\psi-Wx_2$ and
    \begin{align*}
        W=\int_{\S}\left(\psi-\frac{1}{\lambda}\|\omega\|_{L^p}^{\kappa-p}\omega^{p-1}\right)h_1 \ dx.
    \end{align*}
    
    Since $h \in L^{\infty}(\S)$ is an arbitrary function satisfying $h \geq 0$ on $\{0 \leq \omega \leq \delta\}$,
    \begin{align}
        \left\{\begin{aligned}
            \Psi - \frac{1}{\lambda}\|\omega\|_{L^p}^{\kappa-p}\omega^{p-1} & = 0 \quad \text{on } \{\omega > \delta\}, \\
            \Psi -  \frac{1}{\lambda}\|\omega\|_{L^p}^{\kappa-p}\omega^{p-1} & \leq 0 \quad \text{on } \{ 0 \leq \omega \leq  \delta\}. 
        \end{aligned}\right.
        \label{eqn:Psi and omega with para delta without L1}
    \end{align}

    Since $\delta>0$ is arbitrary, sending $\delta \rightarrow 0$ implies
    \begin{align}
        \left\{\begin{aligned}
        \Psi - \frac{1}{\lambda}\|\omega\|_{L^p}^{\kappa-p}\omega^{p-1} & = 0 \quad \text{on } \{\omega > 0\}, \\
        \Psi & \leq 0 \quad \text{on } \{ \omega =0\}.
        \end{aligned}\right.
        \label{eqn:Psi and omega passing delta to 0 without L1}
    \end{align}
    
    Thus $\omega^{p-1} = \lambda\|\omega\|_{L^p}^{p-\kappa}(\psi -W x_2)_+$. To show the uniqueness, suppose there exists some $W_*$, such that $\omega^{p-1} = \lambda\|\omega\|_{L^p}^{p-\kappa}(\psi - W_* x_2)_+$, then $\Psi_*=\psi- W_* x_2$ satisfies \eqref{eqn:Psi and omega with para delta without L1} for $\delta\in (0,\delta_0).$ Hence 
    \begin{align*}
        0\geq \int_{\S}(\Psi_*-\frac{1}{\lambda}\|\omega\|_{L^p}^{\kappa-p}\omega^{p-1}) h = \int_{\S}\left(\psi-W_* x_2 -\frac{1}{\lambda}\|\omega\|_{L^p}^{\kappa-p}\omega^{p-1}\right)h,
    \end{align*}
    for compactly supported $h \in L^{\infty}(\S)$ such that $h \geq 0$ on $\{0 \leq \omega \leq \delta \}$. By taking $h=\pm h_1$, we have 
    \begin{align*}
        W_*=\int_{\S}\left(\psi-\frac{1}{\lambda}\|\omega\|_{L^p}^{\kappa-p}\omega^{p-1}\right)h_1=W.
    \end{align*}
    The uniqueness is obtained. 
\end{proof}

In the half-plane model the positivity of the multiplier is deduced from the structure of the Green's function $G_H$ \cite{abe2022stability}, \cite{abe2025existence}, \cite{abe2025stability}, and this line of argument does not carry over to $\S$. We instead study the structural equation \eqref{eqn:general structure of minimizer} itself: testing it against $\omega$ gives an identity that fixes the sign of $W$ on the branch $\kappa\leq 2$, while on the branch $\kappa=p>2$ the alternatives $W<0$ and $W=0$ are excluded directly.

\begin{prop}\label{prop:positive W}
    Under the same assumptions as in Proposition \ref{prop:general structure}, the constant $W=W(\omega)$ given by the structural analysis \eqref{eqn:general structure of minimizer} is strictly positive.
\end{prop}
\begin{proof} 
    Testing the equation \eqref{eqn:general structure of minimizer} against $\omega$, we have
    \begin{align*}
        \|\omega\|_{L^p}^p =\lambda \|\omega\|_{L^p}^{p-\kappa} \int_{\spt\omega} \omega (\psi-Wx_2) \  dx = \lambda \|\omega\|_{L^p}^{p-\kappa} \left( 2E[\omega] -W\mu \right),
    \end{align*}
    plugging this identity into $E_{\lambda}[\omega]$, we have 
    \begin{align*}
        -I_{\mu,\lambda} = E_{\lambda}[\omega] = \left(1-\frac{2}{\kappa}\right)E[\omega] + \frac{\mu}{\kappa}W,
    \end{align*}
    then 
    \begin{align}
        W=\frac{\kappa}{\mu}\left( - I_{\mu,\lambda} +\left(\frac{2}{\kappa}-1\right)E[\omega] \right). \label{eqn:identity of multiplier W}
    \end{align}
    
    \underline{Case $\kappa\leq 2$.}

    In this case, 
    \begin{align*}
        W=\frac{\kappa}{\mu}\left( - I_{\mu,\lambda} + \left(\frac{2}{\kappa}-1\right)E[\omega] \right) \geq \frac{\kappa}{\mu}\left( - I_{\mu,\lambda} \right) > 0.
    \end{align*}

    \underline{Case $\kappa>2$.} According to the choice of $p,\kappa$ in \eqref{def:choice of p,kappa}, $\kappa=p$. Therefore, the structure of the minimizer degenerates to 
    \begin{align*}
        \omega^{p-1} = \lambda (\psi - W x_2)_+.
    \end{align*}
    
    We argue by contradiction. Suppose $W<0$, then 
    \begin{align*}
        \omega^{p-1} = \lambda (\psi - W x_2)_+ \geq \lambda (- W) x_2,
    \end{align*}
    then
    \begin{align*}
        \int_{\S} \omega^p \ dx \geq (- \lambda  W)^{\frac{p}{p-1}}\int_{\R}\int_{0}^{H_0} x_2^{\frac{p}{p-1}} \ dx_2 dx_1 =+\infty,
    \end{align*}
    which contradicts the assumption $\omega \in L^p(\S).$
    
    Suppose $W=0$, we have $\omega^{p-1}=\lambda \psi$. So that $\psi$ satisfies
    \begin{align*}
        \left\{\begin{aligned}
            -\Delta\psi & =\lambda^{\frac{1}{p-1}} \psi^{\frac{1}{p-1}} && \tt{ in } \S, \\
            \psi & =0 && \tt{ on } \p\S, \\
            \psi & \in L^{\frac{p}{p-1}}(\S).
        \end{aligned}\right.
    \end{align*}
    where the last constraint comes from $\omega\in L^p(\S)$. Multiplying the equation by $\psi$ and integrating by parts yields,
    \begin{align}
        \int_{\S}(\p_1 \psi)^2+ (\p_2 \psi)^2 dx = \int_{\S}|\nabla \psi|^2 dx = \lambda^{\frac{1}{p-1}}   \int_{\S}\psi^{\frac{p}{p-1}} dx. \label{eqn:identity 1 in proof W>0 on S}
    \end{align}

    Next, multiply the equation by $\partial_1\psi$ and integrate in $x_2$,
    \begin{align*}
        - \int_{0}^{H_0} \p_1\psi ( \p_1^2 \psi + \p_2^2\psi ) dx_2 = \lambda^{\frac{1}{p-1}}   \int_{0}^{H_0}  \psi^{\frac{1}{p-1}} \p_1 \psi dx_2.
    \end{align*}
    Integrating by parts in $x_2$, the identity can be written as:
    \begin{align*}
        \frac{1}{2}\frac{d}{dx_1} \int_{0}^{H_0} - (\p_1\psi)^2 + (\p_2\psi)^2 \ dx_2 & = \int_{0}^{H_0} -\p_1\psi \p_1^2 \psi + \p_2\psi \p_1\p_2 \psi \ dx_2, \\ 
        & =\left[ \p_1 \psi \p_2 \psi \right]_{x_2=0}^{x_2=H_0} -\int_{0}^{H_0} \big(\p_1\psi \p_1^2 \psi + \p_1\psi \p^2_2 \psi\big) \ dx_2, \\
        & =0+ \lambda^{\frac{1}{p-1}}   \int_{0}^{H_0}  \psi^{\frac{1}{p-1}} \p_1 \psi \ dx_2, \\
        & = \frac{p-1}{p}\lambda^{\frac{1}{p-1}}   \frac{d}{dx_1} \int_{0}^{H_0}  \psi^{\frac{p}{p-1}} \ dx_2.
    \end{align*}
    Therefore there exists a constant $F\in\R$ independent of $x_1$ such that
    \begin{align*}
        \int_{0}^{H_0} - (\p_1\psi)^2 + (\p_2\psi)^2 - \frac{2(p-1)}{p}\lambda^{\frac{1}{p-1}}  \psi^{\frac{p}{p-1}} dx_2 = F.
    \end{align*}
    Integrating over $\mathbb{R}$ gives
    \begin{align*}
        \int_{\S} - (\p_1\psi)^2 dx + \int_{\S} (\p_2\psi)^2  dx-\frac{2(p-1)}{p}\lambda^{\frac{1}{p-1}}  \int_{\S} \psi^{\frac{p}{p-1}} dx = \int_{\R}F dx_1.
    \end{align*}
    The left hand side is finite by \eqref{eqn:identity 1 in proof W>0 on S} and $\psi \in L^{\frac{p}{p-1}}(\S)$. Thus $\int_{\R}F\,dx_1$ is finite, hence $F=0$. We thus obtain
    \begin{align}
        \int_{\S} - (\p_1\psi)^2 dx + \int_{\S} (\p_2\psi)^2  dx = \frac{2(p-1)}{p}\lambda^{\frac{1}{p-1}}   \int_{\S} \psi^{\frac{p}{p-1}} dx. \label{eqn:identity 2 in proof W>0 on S}
    \end{align}
    Observe that \eqref{eqn:identity 1 in proof W>0 on S} + \eqref{eqn:identity 2 in proof W>0 on S} implies
    \begin{align*}
        \int_{\S}(\p_2\psi)^2 dx = \lambda^{\frac{1}{p-1}}  \left( \frac{p-1}{p} +\frac{1}{2} \right) \int_{\S} \psi^{\frac{p}{p-1}} dx.
    \end{align*}
    Recall the assumption $p>2$ and identity \eqref{eqn:identity 1 in proof W>0 on S}
    \begin{align*}
        0 \leq \int_{\S}(\p_1\psi)^2 \ dx & = \lambda^{\frac{1}{p-1}}  \left( 1 - \frac{p-1}{p} - \frac{1}{2} \right) \int_{\S} \psi^{\frac{p}{p-1}} \ dx, \\
        & = \lambda^{\frac{1}{p-1}}  \left( \frac{1}{p}-\frac{1}{2} \right) \int_{\S} \psi^{\frac{p}{p-1}} \ dx \leq 0,
    \end{align*}
    which implies  
    \begin{align*}
        \int_{\S} \psi^{\frac{p}{p-1}} dx =0.
    \end{align*}
    Hence $\psi\equiv0$ and $\omega=0$, contradicting $I_{\mu,\lambda}<0$.
    
\end{proof}

    

\begin{remark}\label{remark:Linfty bound for minimizers}
    Let $p>1$, \(\mu>0\), \(\lambda>0\), and assume \(I_{\mu,\lambda}<0\). By \eqref{ineq:estimate of stream fct} the stream function of any $\omega\in S_{\mu,\lambda}$ is bounded, and then \eqref{eqn:general structure of minimizer} yields
    \begin{align}
        \|\omega\|_{L^\infty} \leq \lambda^{\frac{1}{p-1}} \|\omega\|_{L^p}^{\frac{p-\kappa}{p-1}}\|(\psi-Wx_2)_+\|_{L^\infty}^{\frac{1}{p-1}} \leq \lambda^{\frac{1}{p-1}} \|\omega\|_{L^p}^{\frac{p-\kappa}{p-1}} \|\psi\|_{L^\infty}^{\frac{1}{p-1}} < \infty. \label{ineq:sup estimate of minimizer}
    \end{align}
    In particular every minimizer is a bounded vorticity. 
\end{remark}

Notice that $\omega\not\equiv0$ for all $\omega\in S_{\mu,\lambda}$, so the structural equation \eqref{eqn:general structure of minimizer} can be rewritten in the form 
\begin{align*}
    c \ \omega^{p-1}=(\psi-Wx_2)_+, \qquad W>0, c>0
\end{align*}
which is exactly same as the equation (3.1) in \cite{abe2025existence}, therefore the $\spt \omega$ should be compact in $\S$.

For $\alpha \in (0, 1]$ and $m\in\mathbb{Z}_{\geq 0}$, let $C^{m,\alpha}(\S)$ be the space of functions $f$ such that $\partial^l_x f$ is uniformly bounded and continuous for $|l| \le m-1$, and $\partial^l_x f$ is $\alpha$-Hölder continuous for $|l| = m$. We denote by $\lceil s \rceil$ the smallest integer greater than or equal to $s \in \mathbb{R}$.

\begin{prop}\label{prop:regularity study}
    Under the same assumptions as in Proposition \ref{prop:general structure}, for any $\omega\in S_{\mu,\lambda}$ we have $\omega\in L^\infty\cap C^{m,\gamma}(\S)$ and $\psi\in L^\infty(\S)\cap W^{2,q}_{loc}(\S)$ for all $q\in(1,\infty)$, where 
    \begin{align}
        m = \left\lceil \frac{1}{p-1} - 1 \right\rceil, \quad \gamma = \frac{1}{p-1} - m \in (0, 1]. \label{eqn:regularity of minimizers}
    \end{align}
    In particular, $\psi \in C^{1,\delta}(\S)$ for all $\delta \in (0, 1)$.
\end{prop}
\begin{proof}
    The proof is the same as the argument of Lemma 4.1 in \cite{abe2025existence}, since the functions studied there share the same structure as the minimizers of the penalized energy given in \eqref{eqn:general structure of minimizer}.

\end{proof}

\begin{prop}\label{prop:compactly support of minimizer}
    Under the same assumptions as in Proposition \ref{prop:general structure}, for any $\omega\in S_{\mu,\lambda}$,  $\spt \omega = \overline{\{x \in \S : \omega > 0\}}$ is compact.
\end{prop}
\begin{proof}
    By \eqref{eqn:general structure of minimizer}, $\{x \in {\S} : \omega > 0\} = \{x \in {\S} : \psi(x)/x_2 > W \}$. By Proposition \ref{prop:regularity study}, the function 
    \begin{align*}
        \frac{\psi(x_1, x_2)}{x_2} = \int_0^1 \partial_{x_2} \psi(x_1, x_2 s)\,ds
    \end{align*}
    is bounded and uniformly continuous in $\S$. Since $\psi/x_2 \in L^2(\S)$ by $\nabla \psi \in L^2(\S)$ and the Hardy's inequality, $\psi/x_2 \to 0$ as $|x| \to \infty$, the assertion follows.
    
\end{proof}

Proposition \ref{prop:compactly support of minimizer} is the first of the four properties that identify a minimizer as a Sadovskii vortex; the traveling-wave property and the contact with the wall are proved in Section \ref{sec:stability}.

\section{Existence of Minimizer}\label{sec:existence of minimizer}

This section focuses on the existence of a minimizer. We follow the route in Section 3 of \cite{abe2022stability}: we first observe that the Steiner symmetrization is applicable (Proposition \ref{prop:steiner symmetrization}), then focus on the decay of the Steiner-symmetrized $\omega$ (Proposition \ref{prop:concentration of kinetic energy}), and finally complete the existence of a minimizer (Proposition \ref{prop:auxiliary convergence theorem} and Corollary \ref{cor:existence of minimizer}).


\begin{prop}[Steiner symmetrization]\label{prop:steiner symmetrization}
For $\omega \ge 0$ satisfying $\omega \in L^p(\S)$ and $x_2\omega \in L^1(\S)$, there exists $\omega^* \ge 0$ such that
\begin{align}
    \begin{aligned}
        &\omega^*(x_1,x_2) = \omega^*(-x_1,x_2), \\
        &\omega^*(x_1,x_2) \text{ is non-increasing for } x_1 > 0.
    \end{aligned}\label{def:symmetry property}
\end{align}
Moreover,
\begin{align}
    \begin{aligned}
        \|\omega^*\|_{L^p} &= \|\omega\|_{L^p}, \\
        \|x_2\omega^*\|_{L^1} &= \|x_2\omega\|_{L^1}, \\
        E[\omega^*] &\ge E[\omega].
    \end{aligned}
\end{align}
\end{prop}
\begin{proof}
    Recall the structure of the Green's function for $\S$, \eqref{def:green's function for strip}. For any fixed $x_2,y_2$, $G$ is a strictly decreasing function with respect to $|x_1-y_1|$. Then the Riesz Rearrangement inequality in the $x_1$-direction can be applied, which directly implies this proposition. See \cite{Fraenkel1974}, Appendix I, and \cite{TurkingtonBruce1983Osvf}, p.1053.

\end{proof}

We observe that if the interpolation inequality is used in the far-field estimate for $\psi$, then the resulting terms involving $\sin(\frac{\pi}{H_0}x_2)$ or $x_2$ cannot provide a good prediction of the uniform decay of the kinetic energy in the far field; this is one of the reasons why the $L^1$-norm enters in \cite{abe2022stability}. In the present paper, therefore, we apply the slice integral over $y_1\in\R$ at fixed $(x_2,y_2)$ to the Green function $G$ (Proposition \ref{prop:slip integral of Green's function}), and hence we obtain the uniform decay of the kinetic energy in which only $\mu$ and the $L^p$-norm are involved.

\begin{prop}\label{prop:slip integral of Green's function}
    For any $x_2,y_2\in(0,H_0)$, 
    \begin{align*}
        \int_{\R} G(x,y) \ dy_1 = \min\{x_2, y_2\}(1-\frac{1}{H_0}\max\{x_2,y_2\}).
    \end{align*}
\end{prop}
\begin{proof}
    Define for any $a,b\in(0,\pi)$,
    \begin{align*}
        I(a,b) := \int_{\R} \ln\left( \frac{\sinh^2s+\sin^2a}{\sinh^2s+\sin^2b} \right) \ ds,
    \end{align*}
    then 
    \begin{align*}
        \p_a I = \int_{\R}\frac{\sin(2a)}{\sinh^2s+\sin^2a} \ ds = 2\sin(2a) \int_{\R}\frac{1}{\cosh(2s)-\cos(2a)} \ ds = 2(\pi-2a).
    \end{align*}
    Since $I(b,b)=0$, then
    \begin{align*}
        I(a,b) = \int_{b}^{a}\p_s I(s,b) \ ds = 2(a-b)(\pi-(a+b)).
    \end{align*}
    Recall another expression to $G$,
    \begin{align}
        G(x,y) = \frac{1}{4\pi} \ln \left( \frac{\sinh^2(\frac{\pi}{2H_0}(x_1-y_1)) + \sin^2(\frac{\pi}{2H_0}(x_2+y_2))}{\sinh^2(\frac{\pi}{2H_0}(x_1-y_1)) + \sin^2(\frac{\pi}{2H_0}(x_2-y_2))} \right), \label{def:another version of green's function}
    \end{align}
    let
    \begin{align*}
        a=\frac{\pi}{2H_0}(x_2+y_2), && b=\frac{\pi}{2H_0}|x_2-y_2|,
    \end{align*}
    then 
    \begin{align*}
        \int_{\R} G(x,y) \ dy_1 & = \frac{H_0}{2\pi^2} \int_{\R} \ln\left( \frac{\sinh^2s+\sin^2a}{\sinh^2s+\sin^2b} \right) \ ds = \frac{H_0}{2\pi^2} I(a,b), \\
        & = \frac{1}{2} \left((x_2 + y_2)-|x_2-y_2|\right)\left(1-\frac{1}{2H_0}\left((x_2 + y_2)+|x_2-y_2|\right)\right), \\
        & = \min\{x_2, y_2\}(1-\frac{1}{H_0}\max\{x_2,y_2\}).
    \end{align*}
    
\end{proof}

\begin{prop}\label{prop:concentration of kinetic energy}
    Let $p>1$, $\omega\in K_\mu$. Suppose \eqref{def:symmetry property} holds for $\omega$. For any $0<a<|x_1|$,
    \begin{align}
        \psi(x) \lesssim \left( \frac{x_2}{\pi (x_1-a)^2} + \frac{1}{2a} \right) \mu. \label{ineq:decay in x1 estimate}
    \end{align}
    Consequently, let $a=\frac{|x_1|}{2}$ and $L>H_0$,
    \begin{align}
        \int_{|x_1|\geq L} \psi \omega \lesssim_{H_0} \mu \|\omega\|_{L^p} L^{-\frac{1}{p}}. \label{ineq:concentration of kinetic energy}
    \end{align}
\end{prop}
\begin{proof}
    Since $\omega$ satisfies \eqref{def:symmetry property}, the stream function $\psi$ is even in $x_1$, and it is sufficient to consider $x_1>a>0$. Let $\omega_{y_2}(y_1)=\omega(y_1,y_2)$, then for any $y_1\geq a$,
    \begin{align*}
        \omega(y) = \omega_{y_2}(y_1) \leq \omega_{y_2}(a) \leq \frac{1}{a} \int_{0}^{a} \omega_{y_2}(s) \ ds \leq \frac{1}{2a}\|\omega_{y_2}\|_{L^1}.
    \end{align*}
    Since 
    \begin{align*}
        \mu=\int_{0}^{H_0}x_2 \int_{\R} \omega_{y_2}(y_1) \ dy_1 dy_2 = \int_{0}^{H_0}x_2 \|\omega_{y_2}\|_{L^1} \ dy_2, 
    \end{align*}
    then $\|\omega_{y_2}\|_{L^1}<\infty$ a.e. in $(0,H_0)$. Therefore, by Proposition \ref{prop:slip integral of Green's function},
    \begin{align*}
        \psi(x) 
        & = \int_{0}^{H_0} \left( \int_{|y_1|\leq a} + \int_{|y_1|\geq a} G(x,y)\omega(y) \ dy_1 \right) \ dy_2, \\
        & \lesssim \int_{0}^{H_0} \left( \int_{|y_1|\leq a} \frac{x_2 y_2}{|x-y|^2} \omega(y) \ dy_1 + \frac{1}{2a}\|\omega_{y_2}\|_{L^1} \int_{|y_1|\geq a} G(x,y) \ dy_1 \right) \ dy_2, \\
        & \leq \int_{0}^{H_0} \frac{x_2 y_2}{(x_1-a)^2} \|\omega_{y_2}\|_{L^1} + \frac{1}{2a}\|\omega_{y_2}\|_{L^1} y_2 \ dy_2, \\
        & = \left( \frac{x_2}{\pi (x_1-a)^2} + \frac{1}{2a} \right) \mu,
    \end{align*}
    this proves \eqref{ineq:decay in x1 estimate}.
    Next, let $a=\frac{|x_1|}{2}$ and $|x_1|\geq L>H_0$, then 
    \begin{align*}
        \psi(x) 
        & \lesssim \left( \frac{4 x_2}{\pi |x_1|^2} + \frac{1}{2a} \right) \mu \leq 3\mu\frac{1}{|x_1|},
    \end{align*}
    thus \eqref{ineq:concentration of kinetic energy} follows by Hölder's inequality,
    \begin{align*}
        \int_{|x_1|\geq L} \psi \omega \lesssim \mu \int_{|x_1|\geq L} \omega(x)\frac{1}{|x_1|} \ dx \lesssim_{H_0} \mu \|\omega\|_{L^p} \left( \int_{L}^{\infty} |x_1|^{-\frac{p}{p-1}} dx_1 \right)^{\frac{p-1}{p}} \lesssim \mu \|\omega\|_{L^p} L^{-\frac{1}{p}}.
    \end{align*}
    
\end{proof}

Proposition \ref{prop:concentration of kinetic energy} implies that the kinetic energy $E[\cdot]$ is continuous with respect to weak convergence in a certain proper subset of $L^p$, as shown in Proposition \ref{prop:strip energy convergence} below.

\begin{prop}[Convergence of the Kinetic Energy]
\label{prop:strip energy convergence}
Assume that the sequence $\{\omega_n\} \subseteq L^p$ and $\{x_2 \omega_n\} \subseteq L^1$ satisfies the following:
\begin{itemize}
    \item There exists some $M>0$ such that 
    \begin{align*}
        \sup_{n} \left\{ \|x_2\omega_n\|_{L^1} +  \|\omega_n\|_{L^p} \right\} \leq M;
    \end{align*}
    \item \(\omega_n \rightharpoonup \omega\) in \(L^p(\S)\).
\end{itemize}
If each $\omega_n$ is nonnegative and satisfies \eqref{def:symmetry property}, then
\(E[\omega_n] \to E[\omega] \) as \(n \rightarrow \infty\).
\end{prop}
\begin{proof}
    Let $\psi_n$ and $\psi$ be stream functions induced by $\omega_n$ and $\omega$. Since \(\omega_n \rightharpoonup \omega\), then $\|x_2\omega\|_{L^1} +  \|\omega\|_{L^p}\leq M$ and $\omega$ satisfy \eqref{def:symmetry property}. For any $\eps>0$, the Proposition \ref{prop:concentration of kinetic energy} implies there exists sufficiently large $L$ such that 
    \begin{align*}
        \int_{|x_1|\geq L}  \psi_n\omega_n \ dx \lesssim_{H_0,M}  \eps.
    \end{align*}
    By suitably increasing the sizes of $L$, we can ensure that the following holds:
    \begin{align*}
        \int_{|x_1|\geq L}  \psi \omega \ dx \lesssim_{H_0,M}  \eps.
    \end{align*}
    Moreover, 
    \begin{align*}
        2E[\omega_n] & = \int_{|x_1|\leq L} \psi_n \omega_n \ + \int_{|x_1|>L} \psi_n \omega_n, \\
        & \leq \int_{|x_1|\leq L}\int_{|x_1|\leq L} G(x,y)\omega_n(x)\omega_n(y) \ dxdy + 2\int_{|x_1|>L} \psi_n \omega_n, \\
        & \leq \int_{|x_1|\leq L}\int_{|x_1|\leq L} G(x,y)\omega_n(x)\omega_n(y) \ dxdy + C(H_0,M) \eps,
    \end{align*}
    a similar result can be obtained for $E[\omega]$. Therefore,
    \begin{align*}
        |E[\omega] - E[\omega_n]| \leq 2C(H_0,M) \eps + \left| \int_{|x_1|\leq L}\int_{|x_1|\leq L} G(x,y)\left( \omega(x)\omega(y) - \omega_n(x)\omega_n(y) \right) \ dxdy \right|.
    \end{align*}
    Since $Q:=\{x\in \S \mid |x_1|\leq L\}$ has finite measure, then $G(x,y) \in L^{p'}(Q \times Q)$ and $\omega_n(x)\omega_n(y) \rightharpoonup \omega(x)\omega(y)$ in $L^p(Q \times Q)$, for sufficiently large $n$,
    \begin{align*}
        |E[\omega] - E[\omega_n]| \leq 3C(H_0,M) \eps.
    \end{align*}
    This concludes the convergence of kinetic energy.
    
\end{proof}

We have already gathered all the ingredients for proving the existence of a minimizer for \eqref{def:minimizing problem}. In the following, we will first define a slightly larger space $\widehat{K}_{\mu}\supseteq K_{\mu}$ and prove the existence of a minimizer in this set, and then strengthen it into a minimizer in $K_{\mu}$. More precisely, for any $p>1$, $\mu>0$ and $I_{\mu,\lambda}<0$,  we define an auxiliary problem 
\begin{align*}
    \widehat{K}_{\mu}= \left\{ \omega\in L^p(\S) \mid \omega\geq 0,  \|x_2\omega\|_{L^1} \leq \mu \right\}, && \widehat{I}_{\mu,\lambda}=\inf_{\omega\in \widehat{K}_{\mu}} \left\{ -E_{\lambda}[\omega] \right\},
\end{align*}
and let $\widehat{S}_{\mu,\lambda}$ be the collection of minimizers of $\widehat{I}_{\mu,\lambda}$ in $\widehat{K}_{\mu}$. We have $\widehat{S}_{\mu,\lambda}\neq \emptyset$ together with an auxiliary convergence theorem.

\begin{prop}\label{prop:auxiliary convergence theorem}
    Let $p,\kappa $ satisfy \eqref{def:choice of p,kappa}, $\mu>0$ and $\widehat{I}_{\mu,\lambda}<0$. We have the following observations.
    \begin{enumerate}
        \item $\widehat{S}_{\mu,\lambda}\neq \emptyset$ and there exists $\omega\in \widehat{S}_{\mu,\lambda}$ that satisfies \eqref{def:symmetry property};
        \item $\|x_2\omega\|_{L^1} = \mu, \forall \ \omega\in\widehat{S}_{\mu,\lambda} $ and hence $\widehat{I}_{\mu,\lambda}=I_{\mu,\lambda}$.
    \end{enumerate}
\end{prop}
\begin{proof}
    For any minimizing sequence $\{\omega_n\}\subseteq \widehat{K}_{\mu}$ to $\widehat{I}_{\mu,\lambda}$, by Steiner symmetrization, we may assume that $\omega_n$ satisfy \eqref{def:symmetry property}. 
    Recall the estimate \eqref{ineq:minimizing seq uniformly bounded}, $\{\omega_n\}$ is uniformly $L^p$-bounded above, there exists $\omega\in L^p$ and a subsequence, still denoted by $\{\omega_n\}$, such that $\omega_n \rightharpoonup \omega$ in $L^p$. By monotone convergence theorem and the weak convergence, we have $\omega\in \widehat{K}_{\mu}$ and satisfies \eqref{def:symmetry property}. Since $\{\omega_n\}$ meet the assumption in Proposition \ref{prop:strip energy convergence},
    \begin{align*}
        -\widehat{I}_{\mu,\lambda} = \lim_{n}E_{\lambda}[\omega_n] \leq E[\omega] -\frac{1}{\kappa\lambda}\liminf_{n}\|\omega_n\|_{L^p}^{\kappa} \leq E[\omega] -\frac{1}{\kappa\lambda}\|\omega\|_{L^p}^{\kappa} \leq -\widehat{I}_{\mu,\lambda}.
    \end{align*}
    Thus 
    \begin{align*}
        -E_{\lambda}[\omega] = \widehat{I}_{\mu,\lambda}, 
    \end{align*}
    this implies $\omega\in \widehat{S}_{\mu,\lambda}$, which concludes the first assertion. 

    Finally, we prove the last observation. Let $\mu_0=\|x_2\omega\|_{L^1}$, by 
    \begin{align*}
        \widehat{I}_{\mu,\lambda} = -E_{\lambda}[\omega] \geq I_{\mu_0,\lambda} \geq \widehat{I}_{\mu,\lambda},
    \end{align*}
    then $\omega$ is a non-trivial minimizer to $I_{\mu_0,\lambda}<0$ in $K_{\mu_0}$. By structural analysis \eqref{eqn:general structure of minimizer}, there exists unique $W>0$ such that 
    \begin{align*}
        \omega^{p-1}=\lambda \|\omega\|_{L^p}^{p-\kappa} (\psi-Wx_2)_+.
    \end{align*}
    Suppose $\mu_0<\mu$. For any $h$ as in the proof of Proposition \ref{prop:general structure}, there is a threshold $\eps_0>0$ such that, for every $0<\eps<\eps_0$, the function $\omega+\eps h$ is nonnegative and 
    \begin{align*}
        \int_{\S}x_2(\omega+\eps h)dx=\mu_0+\eps\int_{\S}x_2 h dx \leq \mu,
    \end{align*}
    thus $\omega+\eps h\in \widehat{K}_\mu$. By $\omega\in \widehat{S}_{\mu}$, 
    \begin{align*}
        0\geq \frac{d}{d\eps}\Bigg|_{\eps=0}E_{\lambda}[\omega+\eps h] = \int_{\S} \left( \psi-\frac{1}{\lambda} \|\omega\|_{L^p}^{{\kappa-p}} \omega^{p-1} \right) h dx.
    \end{align*}
    In the same way as in the proof of Proposition \ref{prop:general structure}, this implies 
    \begin{align*}
        \left\{\begin{aligned}
            \psi-\frac{1}{\lambda} \|\omega\|_{L^p}^{{\kappa-p}} \omega^{p-1} & = 0, && \tt{ on } \{\omega>0\}, \\
            \psi & \leq 0, && \tt{ on } \{\omega=0\}.
        \end{aligned}\right.
    \end{align*}
    Thus $\omega$ satisfy the equation 
    \begin{align*}
        \omega^{p-1}=\lambda \|\omega\|_{L^p}^{p-\kappa} (\psi- 0 x_2)_+.
    \end{align*}
    Thanks to the uniqueness of strictly positive $W$, this yields a contradiction. We proved $\mu_0 = \mu$.
    
\end{proof}

\begin{cor}\label{cor:existence of minimizer}
    Let $p,\kappa $ satisfy \eqref{def:choice of p,kappa}, $\mu>0$ and $I_{\mu,\lambda}<0$. We have $S_{\mu,\lambda}=\widehat{S}_{\mu,\lambda}\neq \emptyset$.
\end{cor}
\begin{proof}
Since $\widehat I_{\mu,\lambda}\le I_{\mu,\lambda}<0$, Proposition \ref{prop:auxiliary convergence theorem} gives
$\emptyset\ne\widehat S_{\mu,\lambda}\subseteq K_\mu$. Then
$S_{\mu,\lambda}=\widehat{S}_{\mu,\lambda}\neq \emptyset$.
    
\end{proof}

\section{A General Convergence Theorem}\label{sec:a general convergence theorem}

This section aims to prove the general convergence theorem on $\S$. Unlike \cite{dong2026massconstrainedsteadyvortices2d}, where we used the decay of the domain and integrability of the Green function, the strategy here follows the classical concentration-compactness argument and then rules out the vanishing and the dichotomy case. However, excluding these cases requires a more comprehensive understanding of $I_{\mu,\lambda}$ regardless of its sign.

\subsection{A Better Understanding of $I_{(\cdot),\lambda}$}

To prepare the general convergence theorem, in particular to exclude the dichotomy case, we need three properties of $I_{(\cdot),\lambda}$: the monotonicity, the strict subadditivity and the continuity. Strict subadditivity is the inequality that the dichotomy case violates; monotonicity and continuity are what carry the split masses to the limit. In \cite{abe2022stability}, \cite{abe2025stability}, \cite{Abe2025StabilityOL} and \cite{abe2025existence} they are obtained by spatial or measure scaling.

\begin{prop}\label{prop:strictly decreasing of I cdot}
    Let $p,\kappa $ satisfy \eqref{def:choice of p,kappa}, $\lambda>0$. Suppose  $0<\tau<\mu$, then $I_{\mu,\lambda} \leq  I_{\tau,\lambda}$. In particular, if $I_{\tau,\lambda}<0$, then $I_{\mu,\lambda} <  I_{\tau,\lambda}$.
\end{prop}
\begin{proof}
    Let $\tau<\mu$. Suppose $I_{\tau,\lambda} =0$, then $I_{\mu,\lambda}\le0=I_{\tau,\lambda}$.

    Suppose $I_{\tau,\lambda}<0$, by Proposition \ref{prop:auxiliary convergence theorem} (2), 
    \begin{align*}
        I_{\mu,\lambda}=\widehat{I}_{\mu,\lambda}\leq \widehat{I}_{\tau,\lambda}\leq I_{\tau,\lambda}<0.
    \end{align*}
    If the equality holds, then any $\omega\in S_{\tau,\lambda}\subseteq \widehat{K}_{\mu}$ is also a minimizer of $\widehat{I}_{\mu,\lambda}$. Then Proposition \ref{prop:auxiliary convergence theorem} (2) tells $\omega\in K_{\mu}$ with $K_{\mu}\cap K_{\tau}=\emptyset$, which is a contradiction. 
    
    
    

    
\end{proof}

Monotonicity alone does not exclude dichotomy: a split of the mass into $\mu_1$ and $\mu_2$ is ruled out only once $I_{\mu,\lambda}$ is strictly smaller than $I_{\mu_1,\lambda}+I_{\mu_2,\lambda}$, and that is what the next statement provides.

\begin{prop}\label{prop:strictly subadditivity}
    Let $p,\kappa $ satisfy \eqref{def:choice of p,kappa}, $\mu>0$ and $I_{\mu,\lambda}<0$. For any $\mu_1,\mu_2>0$ and $\mu=\mu_1+\mu_2$, we have $I_{\mu,\lambda}<I_{\mu_1,\lambda}+I_{\mu_2,\lambda}$.
\end{prop}
\begin{proof}
    \underline{Case $\kappa=2$.} Consider a measure scaling: $\omega\in K_1$, then $\mu\omega\in K_{\mu}$. Then $I_{\mu,\lambda}=\mu^2 I_{1,\lambda}$. This gives continuity. Since $I_{1,\lambda}<0$, then strictly subadditivity follows.

    \noindent\underline{Case $\kappa\neq 2$ and $\exists \ i$ such that $I_{\mu_i,\lambda}=0$.} Without loss of generality we assume $I_{\mu_2,\lambda}=0$, then 
    \begin{align*}
        I_{\mu_1,\lambda}+I_{\mu_2,\lambda} = I_{\mu_1,\lambda}. 
    \end{align*}
    
    If $I_{\mu_1,\lambda}=0$, then $I_{\mu_1,\lambda}+I_{\mu_2,\lambda}=0>I_{\mu,\lambda}$.

    If $I_{\mu_1,\lambda}<0$, then by Proposition \ref{prop:strictly decreasing of I cdot}, $I_{\mu_1,\lambda}+I_{\mu_2,\lambda} > I_{\mu,\lambda}$.

    \noindent\underline{Case $\kappa\neq 2$ and $I_{\mu_i,\lambda}<0$ for all $i=1,2$.} By Corollary \ref{cor:existence of minimizer} and Proposition \ref{prop:compactly support of minimizer}, it is possible to pick non-trivial $\omega_i\in K_{\mu_i}$ that are compactly supported minimizers of $I_{\mu_i,\lambda}$. By proper $x_1$-translation, it is possible to assume $\spt \omega_1 \cap \spt \omega_2 = \emptyset$. Notice that $\omega_1+\omega_2\in K_{\mu}$, then
    \begin{align*}
        I_{\mu,\lambda}
        \leq & -E_{\lambda}[\omega_1+\omega_2], \\
        = & - E_{\lambda}[\omega_1] - E_{\lambda}[\omega_2] - \int_\S \int_\S G(x,y) \omega_1(x) \omega_2(y) dx dy, \\
        < & I_{\mu_1,\lambda} + I_{\mu_2,\lambda},
    \end{align*}
    where the strict inequality in the last step comes from the fact that both $\omega_1$ and $\omega_2$ are non-trivial.
    
\end{proof}

\vspace{1 cm}

\begin{prop}\label{prop:continuous of I_mu}
    Let $(p,\kappa)$ follows \eqref{def:choice of p,kappa}. For any $\lambda>0$, the map $\mu\mapsto I_{\mu,\lambda}$ is continuous on $(0,+\infty)$.
\end{prop}
\begin{proof}
    Let $p,\kappa$ satisfy \eqref{def:choice of p,kappa} and $\lambda>0$. It is worth noting that the case $\kappa=2$ can be concluded from $I_{\mu,\lambda}=\mu^2 I_{1,\lambda}$. In what follows, we present a more general method. Define 
    \begin{align*}
        \mu_*=\inf\{\mu>0 \mid I_{\mu,\lambda}<0\}.
    \end{align*}

    
    By the decreasing property in Proposition \ref{prop:strictly decreasing of I cdot}, $I_{\mu,\lambda}<0$ for any $\mu>\mu_*$. Meanwhile, the case $\mu_*=+\infty$ is trivial, since $I_{(\cdot),\lambda}\equiv0$ is continuous. Therefore, it is free to assume $\mu_*<\infty$.
    
    \noindent\underline{Step 1, continuous $(\mu_*,+\infty)$.}
    Recall the observation \eqref{ineq:minimizing seq uniformly bounded}. One can rewrite the minimizing problem \eqref{def:minimizing problem} for those $I_{\mu,\lambda}<0$ into:
    \begin{align}
        I_{\mu,\lambda}=\inf\left\{ -E_{\lambda}[\omega] \mid \omega\in K_\mu \tt{ and } \|\omega\|_{L^p}\lesssim_{\beta,H_0} \lambda^{\frac{1}{\kappa-2(1-\beta)}} \mu^{\frac{2\beta}{\kappa-2(1-\beta)}} \right\}. \label{def:alternative minimizing problem}
    \end{align}
    Fix any $\mu>\mu_*$. For any $\tau$ sufficiently close to $\mu$ such that $\tau>\mu_*$, 
    \begin{align*}
        I_{\mu,\lambda} & =\inf\left\{ -E_{\lambda}[\omega] \mid \omega\in K_\mu \tt{ and } \|\omega\|_{L^p} \lesssim_{\beta,H_0} \lambda^{\frac{1}{\kappa-2(1-\beta)}} \mu^{\frac{2\beta}{\kappa-2(1-\beta)}} \right\}, \\ 
        & =\inf\left\{ -E_{\lambda}[\frac{\mu}{\tau}\omega] \mid \omega\in K_\tau \tt{ and } \|\omega\|_{L^p} \lesssim_{\beta,H_0} \lambda^{\frac{1}{\kappa-2(1-\beta)}} \mu^{\frac{2-\kappa}{\kappa-2(1-\beta)}} \tau \right\}, \\
        & =\frac{\mu^2}{\tau^2} \inf\left\{  -E_{\lambda}[\omega] - \frac{1}{\kappa \lambda}\left( 1 - \frac{\mu^{\kappa-2}}{\tau^{\kappa-2}} \right)\|\omega\|_{L^p}^{\kappa} \mid \omega\in K_\tau \tt{ and } \|\omega\|_{L^p} \lesssim_{\beta,H_0} \lambda^{\frac{1}{\kappa-2(1-\beta)}} \mu^{\frac{2-\kappa}{\kappa-2(1-\beta)}} \tau \right\}, \\ 
        & \geq \frac{\mu^2}{\tau^2} I_{\tau,\lambda} - \frac{C(\beta,H_0)}{\kappa \lambda}\left| 1 - \frac{\mu^{\kappa-2}}{\tau^{\kappa-2}} \right|\lambda^{\frac{\kappa}{\kappa-2(1-\beta)}} \mu^{2+\frac{(2-\kappa)\kappa}{\kappa-2(1-\beta)}} \tau^{\kappa-2}.
    \end{align*}
    Thus 
    \begin{align*}
        \liminf_{\tau\rightarrow\mu}\left( I_{\mu,\lambda} - I_{\tau,\lambda}\right) 
        & \geq  \liminf_{\tau\rightarrow\mu}\left( \left(\frac{\mu^2}{\tau^2} -1\right)I_{\tau,\lambda} - \frac{C(\beta,H_0)}{\kappa \lambda}\left| 1 - \frac{\mu^{\kappa-2}}{\tau^{\kappa-2}} \right|\lambda^{\frac{\kappa}{\kappa-2(1-\beta)}} \mu^{2+\frac{(2-\kappa)\kappa}{\kappa-2(1-\beta)}} \tau^{\kappa-2} \right), \\
        & = \liminf_{\tau\rightarrow\mu}\left( \left(\frac{\mu^2}{\tau^2} -1\right)I_{\tau,\lambda} \right), \\
        & \geq -C(\beta,H_0)\liminf_{\tau\rightarrow\mu}\left( \left|\frac{\mu^2}{\tau^2} -1\right|\lambda^{\frac{2(1-\beta)}{\kappa-2(1-\beta)}} \mu^{\frac{2\beta\kappa}{\kappa-2(1-\beta)}}\right), \\
        & =0,
    \end{align*}
    where we used the lower bound for $I_{\tau,\lambda}$ given in \eqref{ineq:lower bound of I_mu}. On the other hand, by a similar argument, we have 
    \begin{align*}
        \liminf_{\tau\rightarrow\mu}\left( I_{\tau,\lambda} - I_{\mu,\lambda}\right) 
        & \geq  \liminf_{\tau\rightarrow\mu}\left( \left(\frac{\tau^2}{\mu^2} -1\right)I_{\mu,\lambda} - \frac{C(\beta,H_0)}{\kappa \lambda}\left| 1 - \frac{\tau^{\kappa-2}}{\mu^{\kappa-2}} \right|\lambda^{\frac{{\kappa}}{\kappa-2(1-\beta)}} \tau^{2+\frac{{(2-\kappa)\kappa}}{\kappa-2(1-\beta)}} \mu^{\kappa-2} \right), \\
        & = \liminf_{\tau\rightarrow\mu}\left( \left(\frac{\tau^2}{\mu^2} -1\right)I_{\mu,\lambda} \right), \\
        & =0.
    \end{align*}
    Hence, 
    \begin{align*}
        \lim_{\tau\rightarrow\mu}\left( I_{\tau,\lambda} - I_{\mu,\lambda}\right) =0,
    \end{align*}
    $I_{(\cdot),\lambda}$ is continuous at $\mu$, hence continuous on $(\mu_*,+\infty)$.

    Therefore, if $\mu_*=0$, the proof is finished. Next, we assume $\mu_*\neq 0$ in following steps.

    \noindent\underline{Step 2, $I_{\mu_*,\lambda}=0$.} Suppose not, i.e. $I_{\mu_*,\lambda}<0$, then by Corollary \ref{cor:existence of minimizer} there exists $\omega_{\mu_*}\in K_{\mu_*}$ such that $I_{\mu_*,\lambda}=-E_{\lambda}[\omega_{\mu_*}]$. For any $\mu<\mu_*$, $\frac{\mu}{\mu_*}\omega_{\mu_*}\in K_{\mu}$. Since 
    \begin{align*}
        E_{\lambda}[\frac{\mu}{\mu_*}\omega_*] 
        & = \left( \frac{\mu}{\mu_*} \right)^2 E_{\lambda}[\omega_*] + \frac{1}{\kappa \lambda}\left( \frac{\mu}{\mu_*} \right)^2 \left( 1 - \left( \frac{\mu}{\mu_*} \right)^{\kappa-2} \right)\|\omega_*\|^\kappa_{L^p}, \\
        & = \left( \frac{\mu}{\mu_*} \right)^2 \left( - I_{\mu_*,\lambda} \right) + \frac{1}{\kappa \lambda}\left( \frac{\mu}{\mu_*} \right)^2 \left( 1 - \left( \frac{\mu}{\mu_*} \right)^{\kappa-2} \right)\|\omega_*\|^\kappa_{L^p},
    \end{align*}
    for those $\mu$ sufficiently close to $\mu_*$, 
    \begin{align*}
        E_{\lambda}[\frac{\mu}{\mu_*}\omega_*] \geq  \left( \frac{\mu}{\mu_*} \right)^2 \left( - \frac{1}{2} I_{\mu_*,\lambda} \right)>0.
    \end{align*}
    Thus $0=I_{\mu,\lambda}{\leq}-E_{\lambda}[\frac{\mu}{\mu_*}\omega_*]<0$, contradiction.

   \noindent\underline{Step 3, continuous at $\mu_*$.} Since $I_{\mu,\lambda}=0$ on $(0,\mu_*]$, then it is sufficient to prove that $I_{\mu_n,\lambda}\to 0$ for any sequence $\{\mu_n\}$ decreasing to $\mu_*$.

   For any sequence $\{\mu_n\}$ decreasing to $\mu_*$, by dropping finite terms, it is possible to assume $\mu_n\leq \mu_*+1$ for all $n$. Since $I_{\mu_n,\lambda}<0$, by Corollary \ref{cor:existence of minimizer}, there exist $\omega_n\in S_{\mu_n}$ such that $E_{\lambda}[\omega_n]=-I_{\mu_n,\lambda}$ and $\omega_n$ satisfy \eqref{def:symmetry property} for all $n$. According to the estimate \eqref{ineq:minimizing seq uniformly bounded}, $\{\omega_n\}$ is uniformly bounded in $L^p$, then there exists $\omega_0\in L^p$ such that 
   \begin{align*}
       \omega_n\rightharpoonup \omega_0 \tt{ in } L^p, \tt{ and } \mu_0:=\|x_2{\omega_0}\|_{L^1}\leq \liminf \mu_n = \mu_*.
   \end{align*}
   Notice that $\{\omega_n\}$ and $\omega_0$ meet the assumption to Proposition \ref{prop:strip energy convergence}, then $E[\omega_n] \to E[\omega_0]$. In addition, according to the Proposition \ref{prop:strictly decreasing of I cdot}, $E_{\lambda}[\omega_n]$ is strictly decreasing and bounded below by 0, then $\lim_{n} E_{\lambda}[\omega_n]$ exists and nonnegative. Thus
   \begin{align*}
       \lim_{n\to \infty}\|\omega_n\|_{L^p}^{\kappa} = -\kappa \lambda (\lim_{n} E_{\lambda}[\omega_n] - E[\omega_0]).
   \end{align*}
   Since $I_{\mu_0,\lambda}=0$, then 
   \begin{align*}
       0=-I_{\mu_0,\lambda} 
       & \geq E_{\lambda}[\omega_0] = \lim_{n}E[\omega_n] - \frac{1}{\kappa \lambda}\|\omega_0\|_{L^p}^{\kappa}, \\
       & = \lim_{n}E_{\lambda}[\omega_n] + \frac{1}{\kappa \lambda}\left( \lim_{n}\|\omega_n\|_{L^p}^{\kappa} - \|\omega_0\|_{L^p}^{\kappa} \right), \\
       & \geq \lim_{n}E_{\lambda}[\omega_n] \geq 0.
   \end{align*}
   Hence $\lim_{n}E_{\lambda}[\omega_n]=0$, and this concludes that $I_{(\cdot),\lambda}$ is continuous at $\mu_*$.

   Finally, since $I_{(\cdot),\lambda}=0$ on $(0,\mu_*)$ it is continuous there, and this completes the proof.
    
\end{proof}

\subsection{The general convergence theorem}

We first state the concentration-compactness proposition on $\S$ (Proposition \ref{prop:concentration-compactness lemma}) and then deduce the general convergence theorem (Theorem \ref{thm:general convergence theorem}).

\begin{prop}\label{prop:concentration-compactness lemma}
Let \(0<\mu<\infty\). Let \(\{\rho_n\}\subset L^1(\S)\) satisfy
\begin{align*}
\rho_n\ge 0,\quad n\ge 1,\qquad \int_{{\S}}\rho_n\,dx = \mu_n \to \mu \quad\text{as } n\to\infty .
\end{align*}
There exists a subsequence \(\{\rho_{n_k}\}\) satisfying one of the following:
\begin{enumerate}
\item \textbf{(Compactness)} There exists a sequence \(\{y_k\}\subseteq\overline{\S}\) such that \(\rho_{n_k}(\cdot+y_k)\) is tight, i.e., for every \(\epsilon>0\) there exists \(R>0\) such that
\begin{align*}
\liminf_{k\to\infty}\int_{B(y_k,R)\cap \S}\rho_{n_k}\,dx \ge \mu-\epsilon.
\end{align*}
In addition, it is possible to assume $y_{k,2}=0$ for all $k$.

\item \textbf{(Vanishing)} For each \(R>0\)
\begin{align*}
\lim_{k\to\infty}\sup_{y\in \S}\int_{B(y,R)\cap \S}\rho_{n_k}\,dx = 0 .
\end{align*}

\item \textbf{(Dichotomy)} There exists \(\alpha\in(0,\mu)\) such that for every \(\epsilon>0\) there exist \(k_0\ge 1\) and \(\{\rho_k^1\},\{\rho_k^2\}\subset L^1(\S)\) such that \(\spt\rho_k^1\cap\spt\rho_k^2=\emptyset\), \(0\le\rho_k^i\le\rho_{n_k}\) for \(i=1,2\), and
\begin{align*}
\limsup_{k\to\infty}\Bigl\{\|\rho_{n_k}-\rho_k^1-\rho_k^2\|_{L^1}
+ \Bigl|\int_{{\S}}\rho_k^1\,dx-\alpha\Bigr|
+ \Bigl|\int_{{\S}}\rho_k^2\,dx-(\mu-\alpha)\Bigr|\Bigr\} \le \epsilon ,
\end{align*}
\begin{align*}
d(\spt\rho_k^1,\spt\rho_k^2) \to \infty \quad\text{as } k\to\infty .
\end{align*}
\end{enumerate}
\end{prop}

\begin{proof}
The assertion is proved by Lemma I.1 in \cite{LIONS1984109} for $\R^2$ and the fixed mass \(\mu_n=\mu\) by using Lévy's concentration function. The case of $\mu_n \rightarrow \mu$ is proved by Lemma 4.1 in \cite{abe2022stability} for $\R_+^2$. This proof is a direct consequence of the result in \cite{abe2022stability} upon viewing $L^i(\S)=\{\rho\in L^i(\R_+^2) \mid \spt\rho\subseteq \overline{\S} \}$. From this perspective, the sequence of $\rho_n$ meets the requirement of Lemma 4.1 in \cite{abe2022stability} and then yields three possibilities: compactness, vanishing, or dichotomy.

\begin{enumerate}
\item \textbf{(Compactness)} In this case, the tightness is originally stated with centres $y_k \in \mathbb{R}^2_+$. If $\limsup_k y_{k,2}=\infty$, then for large $k$, the ball $B(y_k, R)$ would not intersect $\mathcal{S}$, forcing the integral to vanish and contradicting tightness. Therefore, $\sup_k y_{k,2} < \infty$. By replacing original $R$ by $R+\limsup_k y_{k,2}$, it is possible to assume ${y_{k,2}}=0$ for all $k$, so that $y_k \in \overline{\S}$ for all $k$.

\item \textbf{(Vanishing)} In this case, one can use the set relation $\S\subseteq \R^2_+$ to conclude for any \(R>0\),
\begin{align*}
0\leq \lim_{k\to\infty}\sup_{y\in \S}\int_{B(y,R)\cap \S}\rho_{n_k}\,dx \leq \lim_{k\to\infty}\sup_{y\in \R_+^2}\int_{B(y,R)\cap \R_+^2}\rho_{n_k}\,dx = 0 .
\end{align*}

\item \textbf{(Dichotomy)} In this case, due to \(0\le\rho_k^i\le\rho_{n_k}\), then $\spt \rho_{k}^i\subseteq \spt\rho_{n_k} \subseteq \overline{\S}$ for \(i=1,2\), so that \(\{\rho_k^1\},\{\rho_k^2\}\subset L^1(\S)\) and conclude the result.
\end{enumerate}

\end{proof}

The following proof is inspired by Theorem 1.3 in \cite{abe2022stability} and Theorem 5.2 in \cite{abe2025existence}. Nevertheless, as a comprehensive and unifying work, we present the complete proof below.

\hspace*{\fill} 

\begin{proof}[Proof of Theorem \ref{thm:general convergence theorem}]

Let $\{ \omega_n \}$ be a minimizing sequence such that $\omega_n\in K_{\mu_n}$, $\mu_n \to \mu$ and ${-E_{\lambda}[\omega_n]} \to I_{\mu,\lambda}$ as $n\to \infty$. By \eqref{ineq:minimizing seq uniformly bounded}, $\{\omega_n\}$ is uniformly bounded in $L^p$. We set $\rho_n = x_2\omega_n$ and apply the Proposition \ref{prop:concentration-compactness lemma}. Then, for
a certain subsequence still denoted by $\{\omega_n\}$, one of the following three cases should occur.

\underline{\textit{Case 1. Dichotomy:}} There exists \(\mu_1\in(0,\mu)\) such that for every \(\epsilon>0\) there exist 
\begin{align*}
    \{x_2\omega_{1,n}\},\{x_2\omega_{2,n}\}\subseteq L^1(\S)
\end{align*}
such that $\spt\omega_{1,n}\cap\spt\omega_{2,n}=\emptyset$, $0\le\omega_{i,n}\le\omega_{n}$ for $i=1,2$, and $\omega_{3,n}=\omega_{n}-\omega_{1,n}-\omega_{2,n}$ satisfies
\begin{align*}
    \limsup_{k\to\infty}\Bigl\{\|x_2\omega_{3,n}\|_{L^1}
    + \Bigl|\mu_{1,n}-\mu_{1}\Bigr|
    + \Bigl|\mu_{2,n}-(\mu-\mu_1)\Bigr|\Bigr\} \leq \epsilon ,
\end{align*}
where 
\begin{align*}
\mu_{1,n}=\int_{\S}x_2\omega_{1,n} dx, && \mu_{2,n}=\int_{\S}x_2\omega_{2,n} dx, 
\end{align*}
and $d_n=d(\spt\omega_{1,n},\spt\omega_{2,n}) \to \infty $ as $n \to \infty$. Choosing a further subsequence, we may assume $\mu_{1,n} \to \mu_{1,\eps} $, $\mu_{2,n}\to \mu_{2,\eps}$ and $\sup_n \|x_2\omega_{3,n}\|_{L^1}\leq 2\eps$. Using estimates \eqref{ineq:estimate of energy crossing term} together with the far-field estimate  of Green's function \eqref{ineq:farfield green's function estimate}, for large $n$, we have
\begin{align*}
    E[\omega_n] = & E[\omega_{1,n}] + E[\omega_{2,n}] + E[\omega_{3,n}] \\
    & + \int_{\S}\int_{\S}G(x,y)(\omega_{1,n}(x)+\omega_{2,n}(x))\omega_{3,n}(y)dxdy + \int_{\S}\int_{\S}G(x,y)\omega_{1,n}(x)\omega_{2,n}(y)dxdy, \\
    \leq & E[\omega_{1,n}] + E[\omega_{2,n}] + C(\beta,H_0)\|\omega_n\|_{L^p}^{2-2\beta}\left(  \|\omega_{3,n}\|_{L_*^1}^{2\beta} + \mu_n^{\beta}\|\omega_{3,n}\|_{L_*^1}^{\beta}\right) + C\mu_n^2 \exp(-\frac{\pi}{H_0}d_n), \\
    \leq & E[\omega_{1,n}] + E[\omega_{2,n}] + C(\beta, H_0, \mu_n, \mu,\lambda)\eps^{\beta} + C\mu_n^2 \exp(-\frac{\pi}{H_0}d_n).
\end{align*}
In addition,
\begin{align*}
    \|\omega_{n}\|_{L^p}^{\kappa} = \left( \int_{\S}\left( \omega_{1,n}+\omega_{2,n}+\omega_{3,n} \right)^p \ dx \right)^{\frac{\kappa}{p}} \geq \left( \int_{\S}\left( \omega_{1,n}+\omega_{2,n}\right)^p \ dx \right)^{\frac{\kappa}{p}}.
\end{align*}
If $\kappa=2$, this is the case $p\in(1,2]$, $\frac{\kappa}{p}\in[1,2)$, thus 
\begin{align*}
    \|\omega_{n}\|_{L^p}^{\kappa} & \geq \left( \int_{\S}\left( \omega_{1,n}+\omega_{2,n}\right)^p \ dx \right)^{\frac{2}{p}} \geq \left( \int_{\S}\left( \omega_{1,n}\right)^p \ dx \right)^{\frac{2}{p}} + \left( \int_{\S}\left( \omega_{2,n}\right)^p \ dx \right)^{\frac{2}{p}}, \\
    & \geq \|\omega_{1,n}\|_{L^p}^{\kappa} + \|\omega_{2,n}\|_{L^p}^{\kappa}.
\end{align*}
If $\kappa \neq 2$, this is the case $\kappa=p$, by $\spt\omega_{1,n}\cap\spt\omega_{2,n}=\emptyset$,
\begin{align*}
    \|\omega_{n}\|_{L^p}^{\kappa} & \geq \int_{\S}\left( \omega_{1,n}+\omega_{2,n}\right)^p \ dx = \int_{\S}\left( \omega_{1,n}\right)^p \ dx + \int_{\S}\left( \omega_{2,n}\right)^p \ dx = \|\omega_{1,n}\|_{L^p}^{\kappa} + \|\omega_{2,n}\|_{L^p}^{\kappa}.
\end{align*}
Therefore we always have
\begin{align*}
    E_{\lambda}[\omega_n] \leq & E[\omega_{1,n}] + E[\omega_{2,n}] + C(\beta, H_0, \mu_n, \mu,\lambda)\eps^{\beta} + C\mu_n^2 \exp(-\frac{\pi}{H_0}d_n) - \frac{1}{\kappa\lambda} \left( \|\omega_{1,n}\|_{L^p}^{\kappa} + \|\omega_{2,n}\|_{L^p}^{\kappa} \right), \\
    = & E_{\lambda}[\omega_{1,n}] + E_{\lambda}[\omega_{2,n}] + C(\beta, H_0, \mu_n, \mu,\lambda)\eps^{\beta} + C\mu_n^2 \exp(-\frac{\pi}{H_0}d_n),
\end{align*}
where we used $|x_1-y_1|\geq d_n-H_0$ and
$\exp(-\frac{\pi}{H_0}(d_n-H_0))=\exp(\pi)\exp(-\frac{\pi}{H_0}d_n)\lesssim \exp(-\frac{\pi}{H_0}d_n)$. Letting $n\to \infty$,
\begin{align*}
    -I_{\mu,\lambda} \leq & \limsup_{n\to \infty} E_{\lambda}[\omega_{1,n}] + \limsup_{n\to \infty} E_{\lambda}[\omega_{2,n}] + C(\beta, H_0, \mu,\lambda)\eps^{\beta}, \\
    \leq & \limsup_{n\to \infty} (-I_{\mu_{1,n}{,\lambda}}) + \limsup_{n\to \infty} (-I_{\mu_{2,n}{,\lambda}}) + C(\beta, H_0, \mu,\lambda)\eps^{\beta}, \\
    = & -I_{\mu_{1,\eps}{,\lambda}} - I_{\mu_{2,\eps}{,\lambda}} + C(\beta, H_0, \mu,\lambda)\eps^{\beta},
\end{align*}
where the last inequality relies on the continuity of $I_{(\cdot),\lambda}$ established in Proposition \ref{prop:continuous of I_mu}. Recall 
\begin{align*}
\limsup_{n\to\infty}\Bigl\{\Bigl|\mu_{1,n}-\mu_1\Bigr|
+ \Bigl|\mu_{2,n}-(\mu-\mu_1)\Bigr|\Bigr\} \le \epsilon,
\end{align*}
for large $n$, whence
\begin{align*}
\Bigl|\mu_{1,\eps}-\mu_1\Bigr|
+ \Bigl|\mu_{2,\eps}-(\mu-\mu_1)\Bigr| \leq 2\epsilon.
\end{align*}
Letting $\eps\to 0$, and using the continuity of $I_{(\cdot),\lambda}$,
\begin{align*}
    I_{\mu,\lambda} \geq I_{\mu_1,\lambda} + I_{\mu-\mu_1,\lambda}.
\end{align*}
This contradicts the strict subadditivity in Proposition \ref{prop:strictly subadditivity}. Hence dichotomy cannot occur.

\underline{\textit{Case 2. Vanishing:}} Suppose that vanishing occurs. Namely, for each \(R>0\)
\begin{align*}
\lim_{k\to\infty}\sup_{y\in \S}\int_{B(y,R+H_0)\cap \S}x_2\omega_{n}\,dx = 0 .
\end{align*}
We shall prove that $\lim_{n\to \infty}E[\omega_n]=0$ and derive a contradiction to $I_{\mu,\lambda}<0$. For $R>\frac{2H_0}{\pi}$ we decompose the energy as
\begin{align*}
    2&E[\omega_n] \\
    & = \iint\limits_{ \{ |x_1-y_1|\geq R\} } + \iint\limits_{\substack{|x_1-y_1|< R, \\ G < R\sin(\frac{\pi}{H_0}x_2)\sin(\frac{\pi}{H_0}y_2)}} + \iint\limits_{\substack{|x_1-y_1|< R, \\ G \geq  R\sin(\frac{\pi}{H_0}x_2)\sin(\frac{\pi}{H_0}y_2)}} G(x,y)\omega_n(x)\omega_n(y) \ dxdy, \\
    & \leq \frac{\mu_n^2}{\pi}\exp(-\frac{\pi}{H_0}R) + R \iint\limits_{ \{ |x-y|< R+H_0\}}  \sin(\frac{\pi}{H_0}x_2)\sin(\frac{\pi}{H_0}y_2)\omega_n(x)\omega_n(y) \ dxdy \\
    & \hspace{5 cm} + \iint\limits_{\substack{|x_1-y_1|< R, \\ G \geq  R\sin(\frac{\pi}{H_0}x_2)\sin(\frac{\pi}{H_0}y_2)}} G(x,y)\omega_n(x)\omega_n(y) \ dxdy , \\
    & \leq \frac{\mu_n^2}{\pi}\exp(-\frac{\pi}{H_0}R) + R \mu_n \sup_{y\in \S}\int_{B(y,R+H_0)\cap \S}\sin(\frac{\pi}{H_0}x_2)\omega_{n} \ dx \\
    & \hspace{5 cm} + \iint\limits_{\substack{|x_1-y_1|< R, \\ G \geq  R\sin(\frac{\pi}{H_0}x_2)\sin(\frac{\pi}{H_0}y_2)}} G(x,y)\omega_n(x)\omega_n(y)dxdy .
\end{align*}
Within the region $\{G \geq  R\sin(\frac{\pi}{H_0}x_2)\sin(\frac{\pi}{H_0}y_2)\}$, the global estimates \eqref{ineq:global green's function estimate} with $\alpha=1$ implies 
$$|x-y|\leq C H_0R^{-\frac{1}{2}}.$$ 
Thus
\begin{align*}
    \iint\limits_{\substack{|x_1-y_1|< R, \\ G \geq  R\sin(\frac{\pi}{H_0}x_2)\sin(\frac{\pi}{H_0}y_2)}} G(x,y)\omega_n(x)\omega_n(y)dxdy \leq \int\limits_{\S}\int\limits_{ \{ |x-y|\leq C H_0R^{-\frac{1}{2}}\} } G(x,y)\omega_n(y)dy ~ \omega_n(x) dx.
\end{align*}
Let $\beta,r,t$ be the parameters involved in the proof of \eqref{ineq:estimate of energy crossing term} in Proposition \ref{prop:estimate for kinetic energy}. As in Proposition \ref{prop:estimate for kinetic energy}, we have 
\begin{align*}
    \int_{\S}\int_{ \{ |x-y|\leq R^{-1/2}\} } & G(x,y)\omega_n(y)dy ~ \omega_n(x) dx \\
    & \lesssim_{\beta,H_0} \int_{\S}\left( \frac{1}{|\cdot|^{2\beta}}\mathbf{1}_{ B(0,C H_0R^{-\frac{1}{2}})} \ast \sin^{\beta}(\frac{\pi}{H_0}\cdot_2)\omega_n(\cdot) \right)(x) \ \sin^{\beta}(\frac{\pi}{H_0}x_2) \omega_n(x) dx, \\ 
    & \leq \left\| \frac{1}{|\cdot|^{2\beta}}\mathbf{1}_{ B(0,C H_0R^{-\frac{1}{2}})} \ast \sin^{\beta}(\frac{\pi}{H_0}\cdot_2)\omega_n(\cdot) \right\|_{s} \|\sin^{\beta}(\frac{\pi}{H_0}x_2)\omega_n \|_r, \\
    & \leq \left\| \frac{1}{|x|^{2\beta}}\mathbf{1}_{ B(0,C H_0R^{-\frac{1}{2}})}\right\|_{t} \|\sin^{\beta}(\frac{\pi}{H_0}x_2)\omega_n \|_r^2, \\
    & \lesssim_{H_0} R^{-1/t +\beta}\|\omega_n\|_{L_*^1}^{2\beta}\|\omega_n\|_{L^p}^{2-2\beta} \lesssim_{\mu_n, \mu, \lambda,\beta,H_0} R^{-1/t +\beta}.
\end{align*}
Since $\beta<\frac{2(p-1)}{3p-2}$, we have $-1/t +\beta<0$, and
\begin{align*}
    \int_{B(y,R)\cap \S}\sin(\frac{\pi}{H_0}x_2)\omega_{n} \ dx \lesssim \int_{B(y,R)\cap \S}x_2\omega_{n} \ dx \leq \int_{B(y,R+H_0)\cap \S}x_2\omega_{n} \ dx.
\end{align*} 
Letting $n\to \infty$ and then $R\to \infty$, 
\begin{align*}
    \lim_{n\to \infty}E[\omega_n] = 0,
\end{align*}
contradicting $I_{\mu,\lambda}<0$. Hence vanishing is also impossible.

\underline{\textit{Case 3. Compactness:}} 
There exists a sequence $\{y_n\} \subset \p\mathbb{R}^2_+$ such that for arbitrary $\eps > 0$, one can find $R_\eps > 0$ with
\begin{align}
    \liminf_{n\to\infty} \int_{B(0,R_\eps)\cap\S} x_2\omega_n(x) \,dx \ge \mu - \eps. \label{ineq:compactness of minimizing sequence}
\end{align}
After a horizontal translation we may assume $y_n=0$. By choosing a further subsequence, there exists $\omega\in L^p(\S)$ such that $\omega_n \rightharpoonup \omega$ in $L^p(\S)$ and
\begin{align}
    \int_{B(0,R_{\eps})\cap\S} x_2 \omega \,dx \ge \mu - \eps. \label{ineq:compactness of weak limit}
\end{align}
Thus, $\|x_2\omega\|_{L^1} = \mu$ and $\omega \in K_\mu$. Since $\sin(\frac{\pi}{H_0}x_2)\leq \frac{\pi}{H_0}x_2$, 
\begin{align}
    \tt{ both }\liminf_{n\to\infty} \int_{\S\setminus B(0,R_\eps)} \sin(\frac{\pi}{H_0}x_2)\omega_n(x) \,dx, \tt{ and } \int_{\S\setminus B(0,R_\eps)} \sin(\frac{\pi}{H_0}x_2)\omega(x) \,dx \lesssim_{H_0} \eps. \label{ineq:compactness of minimizing sequence_sin}
\end{align}

We now show that the kinetic energy converges under this weak convergence. For any $\eps>0$, pick $R=R_\eps$ and write $B_+ = B(0,R) \cap \S$,
\begin{align*}
    2E[\omega_n]= \int_{B_+} \psi_n(x) \omega_n(x) \,dx + \int_{\S \setminus B_+} \psi_n(x) \omega_n(x) \,dx.
\end{align*}
Using the symmetry $G(x,y) = G(y,x)$, 
\begin{align*}
    \int_{B_+} \psi_n(x) \omega_n(x) \,dx
    &= \int_{B_+} \omega_n(x) \left( \int_{B_+} G(x,y) \omega_n(y) \,dy + \int_{\S \setminus B_+} G(x,y) \omega_n(y) \,dy \right) dx, \\
    &\leq \int_{B_+} \int_{B_+} G(x,y) \omega_n(x) \omega_n(y) \,dx\,dy + \int_{\S \setminus B_+} \psi_n(x) \omega_n(x) \,dx,
\end{align*}
hence
\begin{align*}
    0 \leq 2E[\omega_n] - \int_{B_+} \int_{B_+} G(x,y) \omega_n(x) \omega_n(y) \,dx\,dy  \leq 2 \int_{\S \setminus B_+} \psi_n(x) \omega_n(x) \,dx.
\end{align*}
By estimate \eqref{ineq:estimate of energy crossing term} and the compactness of minimizing sequence \eqref{ineq:compactness of minimizing sequence_sin}, 
\begin{align*}
    \int_{\S \setminus B_+} \psi_n(x) \omega_n(x) \,dx = \int_{\S} \psi_n(x) \cdot \omega_n(x)\mathbf{1}_{\S \setminus B_+}(x) \,dx \lesssim_{\beta,H_0} \mu^{\beta}\|\omega_n\|^{2-2\beta}\eps^{\beta}.
\end{align*}
We therefore obtain
\begin{align*}
    \limsup_{n\to \infty}\left| E[\omega_n] - \int_{B_+} \int_{B_+} G(x,y) \omega_n(x) \omega_n(y) \,dx\,dy \right| \lesssim_{\beta, H_0,\mu,\lambda} \eps^{\beta}.
\end{align*}
Similarly, we have
\begin{align*}
    \left| E[\omega] - \int_{B_+} \int_{B_+} G(x,y) \omega(x) \omega(y) \,dx\,dy \right| \lesssim_{\beta, H_0,\mu,\lambda} \eps^{\beta}.
\end{align*}
Since $G(x,y) \in L^{p'}(B_+ \times B_+)$ and $\omega_n(x) \omega_n(y) \rightharpoonup \omega(x) \omega(y)$ in $L^p(B_+ \times B_+)$, 
\begin{align*}
    \lim_{n\to\infty}\iint_{B_+\times B_+}G(x,y)\omega_n(x)\omega_n(y)\,dx\,dy =\iint_{B_+\times B_+}G(x,y)\omega(x)\omega(y)\,dx\,dy.
\end{align*}
Combining these facts gives
\begin{align*}
    & \limsup_{n\to \infty} \left| E[\omega] - E[\omega_n] \right| \lesssim_{\beta, H_0,\mu,\lambda} \eps^{\beta}.
\end{align*}
Letting $\eps\to 0$ yields $\lim_{n\to\infty} E[\omega_n] = E[\omega]$. Consequently, 
\begin{align*}
    -I_{\mu,\lambda}=\lim_{n\rightarrow\infty}E_{\lambda}[\omega_n]\leq \lim_{n\rightarrow\infty}E[\omega_n]-\frac{1}{\kappa\lambda}\liminf_{n\rightarrow\infty}\|\omega_n\|_{p}^{\kappa} \leq E_{\lambda}[\omega]\leq -I_{\mu,\lambda}.
\end{align*}
Thus 
\begin{align*}
    -E_{\lambda}[\omega] = I_{\mu,\lambda}, && \|\omega\|_{p}=\lim_{n\rightarrow\infty}\|\omega_n\|_{p},
\end{align*}
the former shows that $\omega$ is a minimizer of $I_{\mu,\lambda}=\inf_{\omega\in K_{\mu}}\{-E_{\lambda}[\omega]\}$ in $K_{\mu}$, and the latter shows that $\omega_n$ converge to $\omega$ strongly in $L^p$. From the tightness estimate \eqref{ineq:compactness of minimizing sequence}, \eqref{ineq:compactness of weak limit}, we have 
\begin{align*}
    \int_{\S} x_2 |\omega_n - \omega| \,dx
    &= \int_{B(0,R)\cap\S} x_2 |\omega_n - \omega| \,dx + \int_{\S \setminus B(0,R)} x_2 |\omega_n - \omega| \,dx, \\
    &\leq \left( \int_{B(0,{R})\cap{\S}}x_2^{p'}dx \right)^{1/p'}\|\omega_n-\omega\|_{L^p} + 2\eps.
\end{align*}
Sending $n \to \infty$ yields $x_2\omega_n \to x_2\omega$ in $L^1(\S)$.

\end{proof}

\section{Stability with respect to minimizers}\label{sec:stability}

This section proves both assertions of Theorem \ref{thm:stable wrt minimizer}. The first identifies every minimizer as a Sadovskii vortex; it uses the structural equation of Proposition \ref{prop:general structure}, the positivity of the multiplier in Proposition \ref{prop:positive W}, the regularity of Proposition \ref{prop:regularity study} and the compact support of Proposition \ref{prop:compactly support of minimizer}. The second is the Lyapunov stability: Theorem \ref{thm:general convergence theorem} turns a minimizing sequence into a minimizer, and together with Lemma \ref{lem:conservation test} and Corollary \ref{cor:conservation quantities} it yields the stability by contradiction, as follows.


\begin{proof}[Proof of Theorem \ref{thm:stable wrt minimizer-Sadovskii vortex}] 
    By the odd reflection stated in Remark \ref{remark:odd extension} it is enough to verify the four properties on $\S$. Since $S_{\mu,\lambda}\neq\emptyset$ by Corollary \ref{cor:existence of minimizer}, it remains to check compact support, the traveling-wave property with $W\ge W_0$, odd symmetry and touching, in this order.

    \underline{\textit{Compactly supported:}} This is shown by Proposition \ref{prop:compactly support of minimizer}

    \underline{\textit{Traveling wave, $W\geq W_0$:}} 
    For any $\omega\in S_{\mu,\lambda}$, let $W=W(\omega)$ be Lagrange Multiplier identified in Proposition \ref{prop:general structure}. Recall the identity \eqref{eqn:identity of multiplier W}, although the case $\kappa\leq 2$ is trivial, we shall give a more general proof here.

    Suppose there exists a sequence $\{\omega_n\}\subseteq S_{\mu,\lambda}$ such that $W_n:=W(\omega_n)\to 0$, then by general convergence theorem, Theorem \ref{thm:general convergence theorem}, there exists $y_n\in \p\R_+^2$, $\omega_\infty\in S_{\mu,\lambda}$ and a subsequence still denoted by $\omega_n$ such that $\omega_n(\cdot + y_n)\to \omega_\infty$ in $\|\cdot\|_{L^p}+\|x_2\cdot\|_{L^1}$. Then recall \eqref{eqn:identity of multiplier W}, the multiplier $W_\infty$ for $\omega_\infty$ satisfies
    \begin{align*}
        W_{\infty} = \frac{\kappa}{\mu}\left(-\lim_{n}I_{\mu,\lambda} + \left(\frac{2}{\kappa}-1\right)\lim_{n}E[\omega_n]\right) = \lim_n W_n=0,
    \end{align*}
    where we used that $E$ is invariant under the horizontal translation $y_n$ and that $E[\omega_n]\to E[\omega_\infty]$ by \eqref{ineq:estimate of energy crossing term} applied to $\omega_n-\omega_\infty$ and $\omega_n+\omega_\infty$. This contradicts $W_{\infty}>0$ shown in Proposition \ref{prop:positive W}.

    Therefore, set $W_0=W_0(p,\kappa,\mu,\lambda,H_0):=\inf_{\omega\in S_{\mu,\lambda}}W(\omega)>0$, and this is the desired constant in Theorem \ref{thm:stable wrt minimizer}(i).

    \underline{\textit{Traveling wave, traveling:}} Pick arbitrary $\omega_*\in S_{\mu,\lambda}$. 
    For any $t>0$, define $\omega(x,t):=\omega_*(x-We_1t)$, then, by a simple change of variables, the stream function and velocity field induced by $\omega(x,t)$ are 
    \begin{align*}
        \psi(x,t):=\psi_*(x-We_1t), && u(x,t):=u_*(x-We_1t),
    \end{align*}
    where $\psi_*$ and $u_*$ are the stream function and velocity field induced by $\omega_*$.
    \begin{align*}
        \omega_*(u_*-We_1)=-\frac{p-1}{p}\lambda^{\frac{1}{p-1}}\|\omega_*\|_{L^p}^{\frac{p-\kappa}{p-1}}\nabla^\perp( (\psi_*-Wx_2)^\frac{p}{p-1}_+ )
    \end{align*}
    Thus, for any $T>0$, $\omega u\in L^1(\S\times (0,T))$ since $\omega_*$ is compactly supported. For any $\varphi\in C^{\infty}_c(\S\times [0,T))$, let $\Phi(t,y)=\varphi(y+We_1t,t)$, then
    \begin{align*}
        & \int_0^T\int_\S \omega(\p_t\varphi + u\cdot \nabla\varphi) \  dxdt = \int_0^T\int_\S \omega_*(y)(\p_t\Phi -W\p_1\Phi + u_*\cdot \nabla\Phi) \  dydt, \\
        = & \int_0^T\int_\S \omega_*(y)\p_t\Phi \  dydt + \frac{p-1}{p}\lambda^{\frac{1}{p-1}}\|\omega_*\|_{L^p}^{\frac{p-\kappa}{p-1}} \int_0^T\int_\S -\nabla^\perp( (\psi_*-Wy_2)^\frac{p}{p-1}_+ ) \cdot \nabla\Phi \ dy dt.
    \end{align*}
    Integration by parts to $t$ for the first integral and to $\S$ for the second integral,
    \begin{align*}
        & \int_0^T\int_\S \omega(\p_t\varphi + u\cdot \nabla\varphi) \  dxdt = - \int_\S \omega_*(y)\Phi(0) \  dy + 0 = - \int_\S {\omega_*(x)}\varphi(x,0) \  dx.
    \end{align*}
    therefore $\omega(x,t)$ is a weak solution to \eqref{eqn:vorticity equation} with initial data $\omega_*$. This {proves} the traveling property.

    \underline{\textit{Odd symmetric dipole:}} This holds automatically by the odd-in-$x_2$ extension.
    
    \underline{\textit{Touching:}} To finish this property, we begin with two identities. Let $\omega_*\in S_{\mu,\lambda}$ and let $\psi_*$ be its stream function. Since $\omega_*\in L^p$ and $\spt\omega_*$ is compact, $\omega_*\in L^1$. Recall the structural equation \eqref{eqn:general structure of minimizer}, we have
    \begin{align*}
        & \int_{\S}\omega_* \p_2(\psi_*-Wx_2) \ dx
        = \frac{p-1}{p}\lambda^{\frac{1}{p-1}}\|\omega_*\|_{L^p}^{\frac{p-\kappa}{p-1}}
          \int_{\spt\omega_*} \p_2\left( (\psi_*-Wx_2)^{\frac{p}{p-1}} \right) \ dx = 0,
    \end{align*}
    and
    \begin{align*}
        & \int_{\S} \omega_* \p_2\psi_* \ dx
        = \int_{\S} (-\Delta\psi_*) \p_2\psi_* \ dx
        = -\int_{\p\S} \p_n\psi_* \cdot \p_2\psi_* \ ds_x
          + \frac{1}{2}\int_{\S} \p_2|\nabla\psi_*|^2 \ dx, \\
        & = -\frac{1}{2}\int_{\p\S}(\p_2\psi_*)^2n_2\,dx_1 = \frac{1}{2}\int_{\R}\Big((\p_2\psi_*(x_1,0))^2-(\p_2\psi_*(x_1,H_0))^2\Big)\,dx_1.
    \end{align*}
    Combine these identities, we have
    \begin{align*}
        2W\|\omega_*\|_{L^1} = \int_{\R}\Big((\p_2\psi_*(x_1,0))^2-(\p_2\psi_*(x_1,H_0))^2\Big)\,dx_1.
    \end{align*}
    Also, for any $\varphi\in C^{\infty}(0,H_0)$ and $\varphi''\equiv0$, integrating $\varphi\omega_*$ on $\S$ and by parts twice gives
    \begin{align*}
        \int_{\S} \varphi\omega_* \ dx = \varphi(0)\int_{\R}\p_2\psi_*(x_1,0) \ dx_1 - \varphi(H_0)\int_{\R}\p_2\psi_*(x_1,H_0) \ dx_1.
    \end{align*}
    Plugging in $\varphi=x_2$ or $H_0-x_2$ respectively, we have
    \begin{align*}
        \int_{\R}\p_2\psi_*(x_1,0) \ dx_1 = \|\omega_*\|_{L^1}-\frac{\mu}{H_0},
        \qquad
        \int_{\R}\p_2\psi_*(x_1,H_0) \ dx_1 = -\frac{\mu}{H_0}.
    \end{align*}
    Notice that $\psi_*\equiv0$ on $x_2=0$ and $\psi_*>0$ in $\S$, then $\p_2\psi_*(x_1,0) \geq 0$ for any $x_1\in \R$. Thus
    \begin{align*}
        2W\|\omega_*\|_{L^1} \leq \int_{\R}(\p_2\psi_*(x_1,0))^2 \ dx_1 \leq \sup_{x_1\in \R }\p_2\psi_*(x_1,0) \cdot \|\omega_*\|_{L^1},
    \end{align*}
    which is
    \begin{align*}
        \sup_{x_1\in \R }\p_2\psi_*(x_1,0) \geq 2W.
    \end{align*}
    By a proper $x_1$-translation, it is possible to assume
    \begin{align*}
        \p_2\psi_*(0,0) \geq \frac{3}{2}W.
    \end{align*}
    By \eqref{ineq:sup estimate of minimizer} and \eqref{eqn:general structure of minimizer},
    \begin{align*}
        \|\omega_*\|_{L^\infty}^{p-1}
        =\lambda\|\omega_*\|_p^{p-\kappa}\|(\psi_*-Wx_2)_+\|_{L^\infty}
        \leq \lambda\|\omega_*\|_p^{p-\kappa}\|\psi_*\|_{L^\infty}.
    \end{align*}
    Let $\alpha$ be the parameter chosen in Proposition \ref{prop:estimate for kinetic energy}. By \eqref{ineq:estimate of stream fct},
    \begin{align*}
        \|\omega_*\|_{L^\infty}^{p-1}
        \lesssim_{\alpha,H_0}\lambda\|\omega_*\|_{L^1_*}^{\alpha}\|\omega_*\|_p^{\,p-\kappa+1-\alpha}.
    \end{align*}
    Since $\alpha<p-\kappa+1$ on both branches of \eqref{def:choice of p,kappa}, the right-hand side is bounded by a constant depending only on $(p,\kappa,\mu,\lambda,H_0)$, where we used $\|\omega_*\|_{L^1_*}\le\frac{\pi}{H_0}\mu$ and \eqref{ineq:minimizer uniformly bounded}.
    
    By Proposition \ref{prop:regularity study}, $\psi_*\in W^{2,q}_{loc}(\S)$ for every $1<q<\infty$. Fix $q>2$ and set $\alpha_0:=1-\frac2q$. Combining the uniform bound above with the elliptic estimate on $B(0,\rho_0)\cap\S$, $\rho_0:=\min\{1,H_0/2\}$, gives
    \begin{align*}
        \|\psi_*\|_{W^{2,q}(B(0,\rho_0/2)\cap\S)}
        \leq C(q,H_0)\big(\|\psi_*\|_{L^\infty}+\|\omega_*\|_{L^\infty}\big)
        \leq C_0(p,\kappa,\mu,\lambda,H_0),
    \end{align*}
    uniformly over $S_{\mu,\lambda}$. Since $W^{2,q}\hookrightarrow C^{1,\alpha_0}$, the derivative $\p_2\psi_*$ is Hölder continuous on $B(0,\rho_0/2)\cap\S$ with exponent $\alpha_0$ and constant $C_0$:
    \begin{align*}
        |\p_2\psi_*(x)-\p_2\psi_*(0,0)|\leq C_0|x|^{\alpha_0}.
    \end{align*}
    As $\psi_*\not\equiv0$, $C_0>0$; set
    \begin{align*}
        r:=\min\Big\{\frac{\rho_0}{4},\ \Big(\frac{W_0}{4C_0}\Big)^{1/\alpha_0}\Big\}.
    \end{align*}
    For $x\in B(0,r)\cap\S$ we then have
    \begin{align*}
        \p_2\psi_*(x)\geq \p_2\psi_*(0,0)-C_0|x|^{\alpha_0}
        \geq \frac32W-\frac14W_0\geq \frac54W>W.
    \end{align*}
    Therefore $x\in\{\psi_*-Wx_2>0\}=\{\omega_*>0\}\subseteq\spt\omega_*$, i.e.\ $B(0,r)\cap\S\subseteq\spt\omega_*$. This completes the proof.
    
\end{proof}

\begin{proof}[Proof of Theorem \ref{thm:stable wrt minimizer-stability}]
    Suppose \eqref{eqn:stable result} is false. There exists $\epsilon_0>0$, a sequence $\{\xi_{0,n}\}\subseteq C_c^\infty(\S), ~ \xi_{0,n} \geq 0,$ and $t_n$ in the lifespan of the solution $\xi_n$ based on the initial data $\xi_{0,n}$ such that 
    \begin{align*}
        \inf_{\omega\in S_{\mu,\lambda}}\Big\{ \|\xi_{0,n}-\omega\|_{p}+\|x_2(\xi_{0,n}-\omega)\|_{1} \Big\} & \leq 1/n, \\ \inf_{\omega\in S_{\mu,\lambda}}\Big\{ \|\xi_n(t_n)-\omega\|_{p}+\|x_2(\xi_n(t_n)-\omega)\|_{1} \Big\} &> \epsilon_0.
    \end{align*}
    We write $\xi_n=\xi_n(t_n)$ by suppressing $t_n$. We take $\omega_n\in  S_{\mu,\lambda}$ such that $\|\xi_{0,n}-\omega_n\|_{p}+\|x_2(\xi_{0,n}-\omega_n)\|_{1}\rightarrow 0$. By \eqref{ineq:estimate of energy crossing term}, 
    $$ | E_{\lambda}[\xi_{0,n}]+I_{\mu,\lambda} | = | E_{\lambda}[\xi_{0,n}]-E_{\lambda}[\omega_n] | \rightarrow 0 \text{ as } n \rightarrow \infty$$
    Thus $\{\xi_{0,n}\}$ is a minimizing sequence such that $\xi_{0,n}\in K_{\mu_n}, \mu_n\rightarrow\mu$ and $-E_{\lambda}[\xi_{0,n}] \rightarrow I_{\mu,\lambda} $ as $n\rightarrow\infty$.
    
    Since the vorticity is transported along the particle trajectory map, $\|\xi_n\|_{p}=\|\xi_{0,n}\|_{p}$. Corollary \ref{cor:conservation quantities} tells $\|x_2\xi_n\|_1=\|x_2\xi_{0,n}\|_1$. Meanwhile, since the kinetic energy is conserved in time, $\{\xi_{n}\}$ is a minimizing sequence such that $\xi_{n}\in K_{\mu_n}, \mu_n\rightarrow\mu$ and $-E_{\lambda}[\xi_{n}] = -E_{\lambda}[\xi_{0,n}] \rightarrow I_{\mu,\lambda} $ as $n\rightarrow\infty$. By Theorem \ref{thm:general convergence theorem}, there exists a sequence $\{y_n\}\subseteq \p\R_+^2$, a subsequence still denoted by $\{\xi_{n}\}$, and $\xi\in S_{\mu,\lambda}$ such that $\xi_n(\cdot + y_n)\rightarrow\xi$ and $x_2\xi_n(\cdot+y_n)\rightarrow x_2\xi$ in $L^p(\S)$ and $L^1(\S)$ respectively. Sending $n\rightarrow\infty$, 
    \begin{align*}
        0=&\inf_{\omega\in S_{\mu,\lambda}}\Big\{ \|\xi-\omega\|_{p}+\|x_2(\xi-\omega)\|_{1} \Big\},\\
        =&\inf_{\omega\in S_{\mu,\lambda}}\Big\{ \lim_{n\rightarrow\infty}\Big( \|\xi_{n}(\cdot+y_n)-\omega\|_{p}+\|x_2(\xi_{n}(\cdot+y_n)-\omega)\|_{1}\Big) \Big\},\\
        \geq&\liminf_{n\rightarrow\infty}\Big(\inf_{\omega\in S_{\mu,\lambda}}\Big\{ \|\xi_{n}-\omega\|_{p}+\|x_2(\xi_{n}-\omega)\|_{1}\Big\} \Big) 
        \geq \epsilon_0,
    \end{align*}
    where we used that $S_{\mu,\lambda}$ is $x_1$-translation invariant in the last line. We obtained a contradiction.
    
\end{proof}

\bibliographystyle{plain}
\bibliography{sample}


\end{document}